\documentclass[12pt]{amsart}
\usepackage{a4wide,enumerate,xcolor}
\usepackage{amsmath,graphicx,comment,enumerate}
\usepackage{mathtools} 
\allowdisplaybreaks
\usepackage{bm}

\definecolor{bluelinks}{RGB}{13,0,194} 
\usepackage[colorlinks=true, linkcolor=bluelinks, urlcolor=bluelinks, citecolor=bluelinks]{hyperref}

\usepackage{enumitem}
\setlist[itemize]{label={$\bullet$}, leftmargin=12pt, itemsep=3pt}

\let\pa\partial
\let\na\nabla

\newcommand{\N}{{\mathbb N}}
\newcommand{\R}{{\mathbb R}}

\newcommand{\HH}{{\mathbb H}}
\newcommand{\diver}{\operatorname{div}}
\newcommand{\Div}{\operatorname{div}}

\def\dx{\, \mathrm{d}x}
\def\dt{\, \mathrm{d}t}
\def\dd{\, \mathrm{d}}

\newtheorem{theorem}{Theorem}
\newtheorem{lemma}[theorem]{Lemma}

\newtheorem{remark}[theorem]{Remark}

\newtheorem{definition}{Definition}

\begin{document}

\title[A transient compressible fluid model]{{Weak sequential stability for} a transient \\
compressible fluid model for heat-conducting \\
and chemically reacting mixtures}

\author[M. Bul\'{\i}\v{c}ek]{Miroslav Bul\'{\i}\v{c}ek}
\address{Charles University, Faculty of Mathematics and Physics, Sokolovsk\'a 83, 186 75 Praha 8, Czech Republic}
\email{mbul8060@karlin.mff.cuni.cz}

\author[A. J\"ungel]{Ansgar J\"ungel}
\address{Institute of Analysis and Scientific Computing, TU Wien, Wiedner Hauptstra\ss e 8--10, 1040 Wien, Austria}
\email{juengel@tuwien.ac.at}  

\author[M. Pokorn\'y]{Milan Pokorn\'y}
\address{Charles University, Faculty of Mathematics and Physics, Sokolovsk\'a 83, 186 75 Praha 8, Czech Republic}
\email{pokorny@karlin.mff.cuni.cz} 

\author[N. Zamponi]{Nicola Zamponi}
\address{University of Augsburg, Faculty of Mathematics, Sciences and Technology, Universit\"atsstra\ss e 12, 86159 Augsburg, Germany}
\email{nicola.zamponi@uni-a.de} 

\date{\today}

\thanks{The second author acknowledges partial support from the Austrian Science Fund (FWF), grant 10.55776/PAT2687825, and from grant MULT09/2025, funded by the Austrian Federal Ministry for Women, Science and Research and implemented by \"OAD. This work has received funding from the European Research Council (ERC) under the European Union's Horizon 2020 research and innovation programme, ERC Advanced Grant NEUROMORPH, no.~101018153. The work of M. Bul\'\i\v{c}ek and M. Pokorn\'y was partially supported by the Ministry of Education, Youth and Sports of the Czech Republic through the MSTC Danube project No.~8X25032 and by
the Czech Science Foundation (GA\v{C}R), project No.~25-16592S.
N.~Zamponi thanks the University of Augsburg for financial support via the research program ``Forschungspotentiale besser nutzen!''. For open-access purposes, the authors have applied a CC BY public copyright license to any author-accepted manuscript version arising from this submission.} 

\begin{abstract}
{The weak sequential stability of finite energy weak solutions to a transient compressible Navier--Stokes--Fourier system for chemically reacting fluid mixtures with distinct molar masses is proved. The partial mass densities satisfy reaction-cross-diffusion equations with Fick--Onsager fluxes, given by a symmetric, generally non-diagonal mobility matrix, and include thermodiffusion effects. All constitutive relations are derived in a thermodynamically consistent way from a Helmholtz free energy, whose mixing term is modified for technical 
reasons. A key idea is the representation of the pressure as a function of the projected chemical potentials, the total mass density, and the temperature, increasing in the total mass density, which extends the isothermal setting of Dreyer et al.\ \cite{DDGG20} to the non-isothermal case. Combined with the div-curl lemma and the effective viscous flux identity, this yields the strong convergence of the total mass density. As the proof requires an $L^2$ bound, the condition $\gamma\ge 9/5$ needs to be imposed on the adiabatic exponent $\gamma$. The strict convexity of the free energy and bounds on the projected chemical potentials then give the strong convergence of the partial densities and exclude partial vacuum. The novelties are the non-isothermal setting, a different free energy than in Dreyer et al., and a different treatment of the partial densities.}
\end{abstract}

 

\maketitle

\section{Introduction}

The mathematical analysis of multicomponent fluid mixtures with heat conduction and chemical reactions is of considerable interest both from the physical and mathematical perspectives. Such systems arise in a wide range of applications, including combustion processes, atmospheric flows, plasma physics, and chemically reacting gases. This work is concerned with the existence analysis of a transient model for fluid mixtures, coupling Maxwell--Stefan-type diffusion equations with the Navier--Stokes--Fourier system of compressible heat-conducting fluids. The fluid mixture is modeled in a thermodynamically consistent way.
{While \cite{DDGG20} analyzed time-dependent multicomponent fluid mixtures in the isothermal setting and \cite{BJPZ22} investigated stationary mixtures, the present work addresses the time-dependent, non-isothermal case. Compared to the literature, our model is derived in a thermodynamically consistent way from the free energy, employs Fick--Onsager fluxes with a general mobility matrix, and no ``cold pressure'' is needed.}

{Isothermal multicomponent fluid mixtures (possibly chemically reacting or electrically charged)} have already been investigated in several works. In \cite{DDGG20} the authors consider a model consisting of convection-diffusion-reaction equations for
the partial mass densities, Navier--Stokes equations for the barycentric velocity{,} and the Poisson equation for the electrical potential, which includes cross-diffusion as well as a mobility matrix with a nontrivial kernel to ensure mass conservation. The authors prove the global-in-time existence of weak solutions. In \cite{NovPok20} a compressible, isothermal bi-fluid model is considered, which is reformulated as a two-densities Navier--Stokes-like system without diffusion in the mass densities balance. The global-in-time existence of weak solutions for large data is shown. The weak--strong uniqueness principle for the system is then proved in \cite{LiLukPok26} via the relative entropy method. A model for a multicomponent isothermal compressible fluid is studied {is studied in \cite{DruJue20}}, where the velocity is given by the Darcy law and the pressure is defined by a state equation, and the global-in-time existence of weak solutions is proved. In \cite{BoDr21} a model for a multicomponent isothermal compressible fluid is considered, where the diffusion fluxes obey the Fick--Onsager or Maxwell--Stefan closure approach, and its well-posedness is analyzed: the local-in-time and the near-equilibrium existence of strong solutions is proved. The authors extended the analysis to the isothermal incompressible case in \cite{BoDr21_inc}.

Models for heat-conducting, chemically reacting fluid mixtures have already been considered in the literature. In \cite{BoDr15} a system of partial mass and momentum balances coupled with a mixture balance of internal energy is derived via thermodynamic arguments. {Another model is studied in \cite{BPZ17}, describing} the unsteady flows of a heat conducting, electrically charged, chemically reacting non-Newtonian fluid mixture in the incompressible regime. The global-in-time existence of weak solutions for large data is shown.
{The work \cite{MucPokZat18} couples the} the compressible Navier--Stokes--Fourier system and the Maxwell--Stefan equations, describing a chemically reacting, heat-conducting
gaseous mixture; the global-in-time existence of weak solutions on the three-dimensional torus is proved. In \cite{Zat15} a model for a heat conducting, reactive mixture of compressible gases is studied and the sequential stability of weak variational entropy solutions is proved under several simplifying assumptions, including the species diffusion fluxes being linear combinations of the gradients of partial pressures and the presence of a ``cold pressure'' term, which is divergent on the vacuum region.

We consider here an unsteady, compressible Navier--Stokes--Fourier system for chemically reacting, heat conducting fluids, which is derived in a thermodynamically consistent way from a given Helmholtz free energy and which includes cross-diffusion in the partial mass densities balance. We prove {the weak sequential stability (which is the key step of the proof of the global-in-time existence), satisfying the partial mass and momentum balances, as well as total energy and entropy inequalities in place of the total energy balance.} The latter equation cannot be obtained due to a lack of velocity compactness in the convective term in the energy flux, a well-known issue in the theory of compressible heat-conducting fluids. The main challenges in the analysis involve the compactness arguments and arise from the combination of the nonstationary nature of the equations, the presence of cross-diffusion terms in the projected chemical potentials, the fact that the fluid components possess distinct molar masses, and the absence of suitable convex powers of the total mass density in the pressure. Because of these difficulties, in order to show the strong convergence of the total mass density, we develop a novel algebraic framework, where the relevant thermodynamic quantities (in particular, the pressure) are expressed as functions of new variables, namely the projected chemical potentials, the total mass density, and the temperature, in place of the partial mass densities and the temperature. Crucially, the pressure function depends monotonically on the total mass density, a property which is then exploited to show compactness of the total mass density.

Because of the fact that the molar masses are in general distinct, we are not able to replicate the estimates \`a la Feireisl of the oscillation defect measure for the total mass density. {This prevents us from treating the full range $\gamma>3/2$ of adiabatic exponents} as in the case of single-component fluids. We assume instead $\gamma\geq 9/5$, which yields an $L^2$ bound for the total mass density. The strict convexity of the free energy as a function of the partial mass densities is then exploited to show compactness of the latter ones, while thanks to the bounds on the projected chemical potentials, the possibility of a partial vacuum (i.e., some partial mass densities vanishing in non-vacuum regions) is ruled out.

In comparison with \cite{Zat15}, we deduce the whole model from a Helmholtz free energy density in a thermodynamically consistent way, we consider a more general and physically meaningful form for the diffusion fluxes, and we avoid introducing in the pressure either
``cold pressure'' terms, which diverge when the total mass density tends to zero, or convex powers of the total mass density, which simplify considerably the compactness argument.

This work is an extension to the nonstationary case of the analysis performed in \cite{BJPZ22}, where the large-data existence of weak solutions of a steady compressible Navier--Stokes--Fourier system for heat-conducting, chemically reacting fluid mixtures is proved.
The model is thermodynamically consistent and includes cross-diffusion effects. The mathematical tools employed in the analysis in \cite{BJPZ22} partially overlap with the ones used in the present work. In particular, a priori estimates are derived from the entropy and total energy balances, while the compactness for the total mass density follows from higher integrability estimates \`a la Bogovskii for the pressure, the effective viscous flux identity, uniform bounds which relate to Feireisl's oscillation defect measure, and the strict convexity of the free energy density as a function of the partial mass densities. On the other hand, a novel feature of the present work, not addressed in \cite{BJPZ22}, is the representation of the pressure as a function of the projected chemical potentials, the total mass density, and the temperature, with monotone dependence on the total mass density. Furthermore, the analytical difficulties arising from the interplay between thermal effects and time dependence do not occur in \cite{BJPZ22}, where only stationary solutions are considered.

{As mentioned above, weak sequential stability constitutes the main analytical step in the proof of global-in-time existence of solutions. The remaining step consists in constructing approximate solutions that satisfy the same a priori estimates uniformly with respect to the approximation parameters. Such a construction is rather involved and typically requires several levels of approximation (for instance, five in \cite{BJPZ22}). Since this step is primarily technical and does not introduce substantially new analytical ideas, we refrain from presenting the details of the approximation procedure.}

In the remainder of this section, we introduce the model equations, state our main result, and derive a priori estimates. Section 2 is devoted to the development of an algebraic framework that provides the basis for the subsequent analysis. In Section 3, we establish the weak compactness of the sequence of weak solutions.

\subsection{Model equations}

We specify our model equations by introducing the balance equations, constitutive laws, and thermodynamic relations. 

\subsubsection*{Balance equations}

The dynamics of the fluid mixture is governed by the mass balance equations for the partial densities $\varrho_1,\ldots,\varrho_N$,
\begin{align}\label{1.mass}
  \pa_t\varrho_i + \diver(\varrho_i\bm{v} + \bm{J}_i) = r_i
  \quad\mbox{in }\Omega,\ t>0,\ i=1,\ldots,N,
\end{align}
where $\bm{v}$ is the barycentric velocity, $\bm{J}_i$ is the diffusion flux of the $i$th species fulfilling $\sum_{i=1}^N\bm{J}_i=\bm{0}$, $r_i$ are reaction rates satisfying $\sum_{i=1}^N r_i=0$, and $\Omega\subset\R^3$ is a bounded domain with smooth boundary $\pa\Omega$ (in fact, for our needs, a Lipschitz boundary is sufficient, but the omitted construction of approximate solutions requires smoother domains). Summing the mass balances over $i=1,\ldots,N$, the total density $\rho:=\sum_{i=1}^N\varrho_i$ satisfies the mass conservation equation
\begin{align*}
  \pa_t\rho + \diver(\rho\bm{v}) = 0\quad\mbox{in }\Omega,\ t>0.
\end{align*} 
The momentum balance equations read as
\begin{align}\label{1.mom}
  \pa_t(\rho\bm{v}) + \diver(\rho\bm{v}\otimes\bm{v} - \mathbb{S})
  + \na p = \rho\bm{b}\quad\mbox{in }\Omega,\ t>0,
\end{align}
where $\mathbb{S}$ is the viscous stress tensor, $p$ the pressure, and $\bm{b}$ the (given) external body force. The total energy balance equation for the specific total energy $E$ is given by
\begin{align}\label{1.ene}
  \pa_t(\rho E) + \diver(\rho E\bm{v} + \bm{Q} - \mathbb{S}\bm{v}
  + p\bm{v}) = \rho\bm{b}\cdot\bm{v} \quad\mbox{in }\Omega,\ t>0,
\end{align}
where $\bm{Q}$ is the heat flux. Recall that $E= e + \frac 12 |\bm{v}|^2$, where $e$ is the specific internal energy. We impose no-flux boundary conditions for the diffusion fluxes, either no-slip or Navier (total slip) boundary conditions for the velocity, and Robin-type conditions for the temperature:
\begin{align}\label{1.bcJ}
  & \bm{J}_i\cdot\bm{\nu} = 0\quad\mbox{on }\pa\Omega, 
  \quad i=1,\ldots,N, \\
  & \bm{v} = \bm{0} \quad\mbox{or}\quad
  \bm{v}\cdot\bm\nu = 0, \ \mathbb{S}\bm\nu\times\bm\nu = \bm{0}
  \quad\mbox{on }\pa\Omega, \label{1.bcv} \\
  & \bm{Q}\cdot\bm{\nu} + \alpha(\vartheta_0-\vartheta) = 0
  \quad\mbox{on }\pa\Omega,\ t>0, \label{1.bct}
\end{align}
where $\alpha\ge 0$. For $\alpha>0$, the boundary condition for the temperature describes heat exchange with the surroundings, with the normal component of the heat flux being proportional to the temperature difference $\vartheta-\vartheta_0$, where $\vartheta_0$ denotes the {temperature of the surrounding environment. If $\alpha=0$, the boundary is both impermeable to mass transport and thermally insulating}. We impose the initial conditions
\begin{align}\label{1.ic} 
  \varrho_i(0,\cdot) = \varrho_i^0, \quad 
  (\rho\bm{v})(0,\cdot) = \rho^0\bm{v}^0, \quad
  (\rho e)(0,\cdot) = \rho^0 e^0\quad\mbox{in }\Omega,\ i=1,\ldots,N,
\end{align}
where $\rho^0 = \sum_{i=1}^N \varrho_i^0$. {We assume that $e^0 = e(\vec\varrho^{\,0},\vartheta^0)$, $s^0 = s(\vec\varrho^{\,0},\vartheta^0)$, i.e., the initial data are $(\vec\varrho^{\,0},\bm{v}^0,\vartheta^0)$.}

\subsubsection*{Constitutive equations}

Next, we specify the viscous stress tensor $\mathbb{S}$, heat flux $\bm{Q}$, diffusion flux $\bm{J}_i$, and the reaction rates $r_i$. The viscous stress tensor is a linear function of the symmetric velocity gradient $\mathbb{D}(\bm{v}) = \frac12(\na \bm{v}+\na \bm{v}^T)$,
\begin{align}\label{1.S}
  \mathbb{S} = 2{\lambda_1(\vartheta)}\bigg(\mathbb{D}(\bm{v}) 
  - \frac13\diver \bm{v}\mathbb{I}\bigg) 
  + {\lambda_2(\vartheta)}\diver \bm{v}\mathbb{I},
\end{align}
where $\lambda_1(\vartheta)$ and $\lambda_2(\vartheta)$ are the temperature-dependent shear and bulk viscosity coefficients, respectively, $\vartheta$ is the temperature, and $\mathbb{I}$ is the identity matrix in $\R^{3\times 3}$.

The diffusion flux $\bm{J}_i$ is a linear combination of the thermodynamic forces $\na(\mu_i/\vartheta)$ and $\na(-1/\vartheta)$,
\begin{align}\label{1.J}
  \bm{J}_i = -\sum_{j=1}^N M_{ij}\na\bigg(\frac{\mu_j}{\vartheta}\bigg)
  + M_i\na\bigg(\frac{1}{\vartheta}\bigg), \quad i=1,\ldots,N,
\end{align}
where $M_{ij}=M_{ij}(\vec{\varrho},\vartheta)$ are the multicomponent diffusion coefficients and $M_{i}=M_{i}(\vec{\rho},\vartheta)$ are thermal diffusion coefficients, denoting $\vec{\varrho}=(\varrho_1,\ldots,\varrho_N)$. The chemical potential $\mu_i$ is calculated from the free energy, which is detailed below. The mobility matrix $(M_{ij})_{i,j=1}^N$ is symmetric, by Onsager's reciprocal principle. To fulfill total mass conservation, the sum of all diffusion fluxes must vanish. Thus, the mobility matrix has a nontrivial kernel containing $\mathrm{span}\{\vec{1}\}$ (with $\vec{1}=(1,\ldots,1)\in\R^N$), and accordingly, we assume that
\begin{align*}
  \sum_{i=1}^N M_{ij} = \sum_{i=1}^NM_i = 0\quad\mbox{for }j=1,\ldots,N.
\end{align*}
In particular, the mobility matrix is positive definite on a subspace only, and we suppose that there exists $c_M>0$ such that for all $(\vec{\varrho},\vartheta) \in \R_{+}^{N+1}$,
\begin{align*}
  \sum_{i,j=1}^N M_{ij}z_iz_j \ge c_M|\Pi \vec{z}|^2
  \quad\mbox{for all }\vec{z}\in\R^N,
\end{align*}
where $\Pi=\mathbb{I}-\vec{1}\otimes\vec{1}/N$ is the orthogonal projector on $\mathrm{span}\{\vec{1}\}^\perp$. We refer to \eqref{1.J} as the Maxwell--Stefan fluxes in the Fick--Onsager form \cite{BoDr23}.

The heat flux consists of the Fourier law and a molecular diffusion term, 
\begin{align}\label{1.Q}
  \bm{Q} = -\kappa(\vartheta)\na\vartheta 
  - \sum_{i=1}^N M_i\na\bigg(\frac{\mu_i}{\vartheta}\bigg),
\end{align}
where $\kappa(\vartheta)$ is the thermal conductivity. Finally, we suppose that the reaction rates $r_i=r_i(\Pi(\vec\mu/\vartheta),\vartheta,{\rho})$ are functions of the projections $\Pi(\vec\mu/\vartheta)$, the temperature $\vartheta$, {as well as the total mass density $\rho$}, and they satisfy $\sum_{i=1}^N r_i=0$. Structural conditions are specified in the following subsection.

\subsubsection*{Thermodynamics}

The chemical potentials $\mu_i$, pressure $p$, specific internal energy $e$, specific total energy $E$, and specific entropy $s$ are determined from the Helmholtz free energy $\psi$. The free energy can in principle be chosen as a rather general function of $(\vec{\varrho},\vartheta)$ satisfying certain convexity properties (see hypotheses (H6) and (H7) in \cite{BJPZ22}). Here, we prefer to work with a specific choice to simplify the arguments:
\begin{align}\label{1.psi}
  \rho\psi = \frac{{n_{\rm tot}^\gamma}}{\gamma-1}
  - c_W\rho\vartheta\ln\vartheta - \vartheta^4 
  + \vartheta\rho\ln\rho + \sum_{i=1}^N n_i\ln n_i,
\end{align}
where $n_i=\varrho_i/m_i$ is the number density, $m_i$ the molar mass of the $i$th species, and {$n_{\rm tot}=\sum_{i=1}^N n_i$} the total number density. The first term is the mechanical energy. The power-law relationship for the total number density yields a nonlinear dependence of the pressure on $n_{\rm tot}$, which is typical for adiabatic processes, for instance. Mathematically, $\gamma>1$ is required to obtain a convex dependence on $n_{\rm tot}$, related to volume extension; see \cite[page 3]{BoDr21} or \cite[formula (19)]{DDGG20}. The second term describes the thermal energy with the specific heat capacity $c_W>0$. The third term expresses the thermal radiation energy \cite[Sec.~1.4.3]{FeNo17}. The remaining two terms are associated to the energy of mixing. Physically, we expect the expression $\vartheta\sum_{i=1}^N n_i\ln n_i$. However, we are unable to prove the strong convergence of the partial densities in the presence of the factor $\vartheta$, as we do not have a lower bound for $\vartheta$. The term $\vartheta\rho\ln\rho$ is added to obtain the pressure contribution $\vartheta\rho$, which is related to the ideal gas law. {If all molar masses are equal (and normalized to one), the term $\rho\vartheta$ in the pressure coincides with the ideal-gas pressure $n_{\rm tot}\vartheta$.} In the general case, the last two terms in \eqref{1.psi} yield an approximate model, needed for mathematical reasons, namely to derive the strong convergence of the partial densities.

Based on the specification of the free energy \eqref{1.psi}, we can derive the remaining quantities in a thermodynamically consistent way:
\begin{align}
  \mu_i &= \frac{\pa(\rho\psi)}{\pa\varrho_i}
  = \frac{\gamma}{\gamma-1}\frac{n_{\rm tot}^{\gamma-1}}{m_i}
  - c_W\vartheta\ln\vartheta + \vartheta(\ln\rho+1)
  + \frac{1}{m_i}(\ln n_i+1), \label{1.mu} \\
  \rho s &= -\frac{\pa(\rho\psi)}{\pa\vartheta}
  = c_W\rho(\ln\vartheta+1) + 4\vartheta^3 - \rho\ln\rho, \label{1.s} \\
  \rho e &= \rho\psi - \vartheta\frac{\pa(\rho\psi)}{\pa\vartheta}
  = \frac{n_{\rm tot}^\gamma}{\gamma-1}
  + c_W\rho\vartheta + 3\vartheta^4 + \sum_{i=1}^N n_i\ln n_i, 
  \label{1.e} \\
  p &= -\rho\psi + \sum_{i=1}^N\varrho_i\mu_i
  = n_{\rm tot}^\gamma + \vartheta^4 + \rho\vartheta 
  + n_{\rm tot}. \label{1.p}
\end{align}

\subsubsection*{Summary}

Our model consists of the evolution equations \eqref{1.mass}--\eqref{1.ene} for the partial densities $\varrho_1,\ldots,\varrho_N$, velocity $\bm{v}$, and energy density $\rho e$ with the boundary conditions \eqref{1.bcJ}--\eqref{1.bct} and initial conditions \eqref{1.ic}; the constitutive equations \eqref{1.S}--\eqref{1.Q} for the viscous stress tensor $\mathbb{S}$, diffusion fluxes $\bm{J}_1,\ldots,\bm{J}_N$, and heat flux $\bm{Q}$; and the thermodynamic definitions \eqref{1.mu}--\eqref{1.p} for the chemical potentials $\mu_1,\ldots,\mu_N$, entropy density $\rho s$, energy density $\rho e$, and pressure $p$, derived from the Helmholtz free energy \eqref{1.psi}. 

\subsection{Assumptions and main result}

We aim to prove existence of solutions without any assumption on the length of the time interval or on the size of the data. It is well known that for the equations of compressible fluid thermodynamics we are limited to weak solutions. Moreover, we cannot consider the equation for the total energy balance (due to the lack of compactness {of the velocity in the terms $\rho|\bm{v}|^2\bm{v}$, $\mathbb{S}\bm{v}$ and $p\bm{v}$ in the energy flux}), and we must replace it by the energy inequality (the total energy balance integrated over the domain $\Omega$) and by the entropy inequality (although, formally, for smooth solutions we can write the entropy equality). It is well known that in the single-species case (the Navier--Stokes--Fourier equations), together with the weak formulation of the momentum and continuity equations, this formulation is consistent in the sense that any such weak solution which is sufficiently regular is in fact a classical solution to the original problem, and it satisfies the entropy equality as well as the total and internal energy balance in the classical sense. An analogous result can be established in the present setting by adapting the argument for single-species flows  (cf.\ the arguments in \cite{FeNo17}).

Let $T>0$ be arbitrary but finite. The weak formulation of the balance of species reads (we assume that all quantities are such that all the integrals below are finite)
\begin{equation} \label{partial_masses_weak}
\int_0^T\int_\Omega  \bigg(\varrho_i \pa_t \phi + (\varrho_i \bm{v} + \bm{J}_i)\cdot \nabla \phi \bigg) \dx\dt  + \int_0^T \int_\Omega r_i \phi \dx\dt + \int_\Omega \varrho_{i}^0 \phi(0,\cdot)\dx = 0
\end{equation}
for all $\phi \in C^\infty_0([0,T)\times \overline{\Omega})$, $i=1,2,\dots, N$. Since $\sum_{i=1}^N\bm{J}_i=\bm{0}$ and $\sum_{i=1}^N r_i=0$, summing the individual mass balance equations yields the continuity equation for the total mass density for all $\phi \in C^\infty_0([0,T)\times \overline{\Omega})$,
\begin{equation*} 
\int_0^T \int_\Omega \bigg (\rho\pa_t \phi  + \rho \bm{v}\cdot \nabla \phi \bigg)\dx\dt + \int_\Omega \rho^0 \phi(0,\cdot)\dx =0.
\end{equation*}

For the momentum equation, taking into account the form of the stress tensor, we have 
\begin{align} \label{lin_mom_weak}
&\int_0^T \int_\Omega \bigg[\rho \bm{v} \cdot \pa_t\bm{\varphi} + \rho (\bm{v}\otimes\bm{v}):\nabla \bm{\varphi} -2\lambda_1(\vartheta) \bigg(\frac 12 (\nabla \bm{v} + \nabla^T\bm{v}) - \frac 13 \Div\bm{v} \mathbb{I}\bigg):\nabla \bm{\varphi} \bigg]\dx\dt \\
& + \int_0^T \int_\Omega \bigg( - \lambda_2(\vartheta) \Div \bm{v} \Div\bm{\varphi} + p \Div \bm{\varphi} + \rho \bm{b}\cdot \bm{\varphi} \bigg) \dx\dt + \int_\Omega \rho^0 \bm{v}^0 \cdot \bm{\varphi}(0,\cdot)\dx = 0
\end{align}
for all $\bm{\varphi} \in C^\infty_0 ([0,T)\times \Omega)$ if we consider the Dirichlet boundary condition ($\bm{v} = \bm{0}$ on $\partial \Omega$), and $\bm{\varphi} \in C^\infty ([0,T]\times \overline{\Omega})$ with $\bm{\varphi}(T,\cdot) = \bm{0}$ and $\bm{\varphi} \cdot \bm{\nu} =0$ on $[0,T]\times \partial \Omega$ if we consider the total slip (Navier) boundary condition for the velocity. 

The entropy inequality has the form
\begin{align}\label{entropy_ineq_weak}
 & \int_0^T \int_\Omega  \bigg(-\sum_{i=1}^N \bm{J}_i \cdot \nabla \bigg(\frac{\mu_i}{\vartheta}\bigg) + \bm{Q} \cdot \nabla \bigg(\frac 1\vartheta\bigg) - \sum_{i=1}^N r_i \frac{\mu_i}{\vartheta}  + \frac{\mathbb{S}:\nabla \bm{v}}{\vartheta}\bigg) \phi \dx\dt  \\
 &+ \alpha \int_0^T \int_{\partial \Omega} \frac{\vartheta_0}{\vartheta}\phi \dd S \dt \leq  -\int_0^T\int_\Omega \bigg[\rho s \partial_t \phi +\bigg(\rho \bm{v} s {{}- \sum_{i=1}^N \frac{\mu_i}{\vartheta} \bm{J}_i +\frac{1}{\vartheta}\bm{Q}}\bigg)\cdot \nabla \phi\bigg]\dx\dt 
  \nonumber \\
 & +\alpha \int_0^T \int_{\partial \Omega} \phi \dd S \dt -\int_\Omega \rho^0 s^0 \phi(0,\cdot)\dx \nonumber 
\end{align}
for all $\phi \in C^\infty_0([0,T)\times \overline{\Omega})$, $\phi \geq 0$.

Although we cannot work with the weak formulation of the total energy balance, we still have (and need) the total energy inequality. Recalling that the total energy $\rho E := \rho e + \frac 12 \rho |\bm{v}|^2$ we assume the total energy inequality in the form
\begin{equation} \label{energy_inequality_1}
\begin{aligned}
&\int_\Omega \bigg( \frac{n_{\rm tot}^\gamma}{\gamma-1} + 3 \vartheta^4 + c_W \rho \vartheta  + \sum_{i=1}^N n_i \ln n_i + \frac 12 \rho|\bm{v}|^2\bigg)(t,\cdot)\dx + \alpha \int_0^t \int_{\partial \Omega} \vartheta \dd S \dd\tau \\
&\leq \int_0^t\int_\Omega  \rho \bm{b}\cdot \bm{v} \dx\dd\tau + \int_\Omega \rho^0 E^0\dx + \alpha \int_0^t \int_{\partial \Omega} \vartheta_0  \dd S\dd\tau
\end{aligned}
\end{equation}
for a.e.\ $t\in(0,T)$, where $E^0 = e^0 + \frac 12 |\bm{v}^0|^2$.

{
\begin{definition}[Weak solution]\label{weak_solution}
Let $\Theta:=\min\{2\gamma/3-1,\gamma/4\}$. For a function $\rho\ge 0$ on $\Omega_T:=(0,T)\times\Omega$, we write
$\Omega_T^+:=\{(t,x)\in\Omega_T:\rho(t,x)>0\}$ (non-vacuum set) and $\Omega_T^0:=\Omega_T\setminus\Omega_T^+$ (vacuum set).
We call $(\vec\varrho,\bm v,\vartheta,\vec\zeta,\hat r,\hat{\bm F})$ a weak solution to 
\eqref{1.mass}--\eqref{1.ene}, \eqref{1.bcJ}--\eqref{1.ic} if, with $\rho=\sum_{i=1}^N\varrho_i$:
\begin{align*}
  & \varrho_i\ge 0, \quad 
  \varrho_i\in L^\infty(0,T;L^\gamma(\Omega))
  \cap L^{\gamma+\Theta}(\Omega_T), \quad 
  \bm v\in L^2(0,T;W^{1,2}(\Omega;\R^3)), \\
  & \vartheta>0, \quad \vartheta\in L^\infty(0,T;L^4(\Omega)), \quad
  \vartheta^{m/2},\ln\vartheta\in L^2(0,T;W^{1,2}(\Omega)), \\
  & \vec\zeta\in L^2(0,T;W^{1,2}(\Omega;\R^N))\cap L^q(\Omega_T;\R^N),
\end{align*}
with $\vec\zeta\in\mathrm{span}\{\vec 1\}^\perp$ a.e.; $\hat r\in L^p(\Omega_T;\R^N)$, $\hat{\bm F}\in L^p(\Omega_T;\R^3)$ for some $p>1$, with $\sum_{i=1}^N\hat r_i=0$ and $\hat r=0$, $\hat{\bm F}=0$ a.e.\ in $\Omega_T^+$. The boundary conditions \eqref{1.bcv} for $\bm{v}$ hold in the sense of traces. It holds that $\varrho_i>0$ for $i=1,\ldots,N$ and
$\vec\zeta=\Pi\big(\vec\mu(\vec\varrho,\vartheta)/\vartheta\big)$ a.e.\ in $\Omega_T^+$ (compatibility on the non-vacuum set). With
\begin{align*}
\bm J_i&:=-\sum_{j=1}^N M_{ij}(\vec\varrho,\vartheta)\na\zeta_j+M_i(\vec\varrho,\vartheta)\na\Big(\frac1\vartheta\Big),\qquad
\bm Q:=-\kappa(\vartheta)\na\vartheta-\sum_{i=1}^N M_i(\vec\varrho,\vartheta)\na\zeta_i,\\
R_i&:=r_i(\vec\zeta,\vartheta,\rho)\,\mathbf 1_{\Omega_T^+}+\hat r_i\,\mathbf 1_{\Omega_T^0}\quad\mbox{for } i=1,\ldots,N,
\end{align*}
the partial mass balances \eqref{partial_masses_weak} hold with $r_i$ replaced by $R_i$, the momentum balance \eqref{lin_mom_weak} and the energy inequality \eqref{energy_inequality_1} hold, and the entropy inequality
\begin{align*}
\int_0^T&\int_\Omega\bigg(\sum_{i,j=1}^N M_{ij}\na\zeta_i\cdot\na\zeta_j
-2\sum_{i=1}^N M_i\na\bigg(\frac1\vartheta\bigg)\cdot\na\zeta_i 
+\kappa(\vartheta)\frac{|\na\vartheta|^2}{\vartheta^2} \\
&\phantom{xx}+\frac{\mathbb S:\na\bm v}{\vartheta}
-\mathbf 1_{\Omega_T^+}\sum_{i=1}^N r_i(\vec\zeta,\vartheta,\rho)\zeta_i\bigg)\phi\dx\dt
+\alpha\int_0^T\!\!\int_{\pa\Omega}\frac{\vartheta_0}{\vartheta}\phi\dd S\dt \\
&\le -\int_0^T\!\!\int_\Omega\bigg[\rho s\,\pa_t\phi+\bigg(\rho s\bm v+\frac{\bm Q}{\vartheta}
-\mathbf 1_{\Omega_T^+}\sum_{i=1}^N\zeta_i\bm J_i+\hat{\bm F}\bigg)\cdot\na\phi\bigg]\dx\dt \\
&\phantom{xx}+\alpha\int_0^T\!\!\int_{\pa\Omega}\phi\dd S\dt-\int_\Omega\rho^0s^0\phi(0,\cdot)\dx
\end{align*}
holds for all $\phi\in C_0^\infty([0,T)\times\overline\Omega)$ with $\phi\ge 0$.
\end{definition}}

\begin{remark}\rm\label{rem.vacuum}
(i) In $\Omega_T^+$, the compatibility on the non-vacuum set and $\sum_{i}M_{ij}=\sum_iM_i=0$ (together with the symmetry of $(M_{ij})$) show that
$\bm J_i$, $\bm Q$ coincide with \eqref{1.J}, \eqref{1.Q}, that $R_i=r_i(\Pi(\vec\mu/\vartheta),\vartheta,\rho)$, and,
since $\sum_i\bm J_i=0$, that $\sum_i\zeta_i\bm J_i=\sum_i(\mu_i/\vartheta)\bm J_i$. Hence, if $|\Omega_T^0|=0$, then 
$\hat r=0$, $\hat{\bm F}=0$, and the definition reduces to the classical one (with $\vec\zeta=\Pi(\vec\mu/\vartheta)$ a.e.).
The quantities $p$, $\rho e$, and $\rho s$ depend only on $(\vec\varrho,\vartheta)$ and are well defined at vacuum.

(ii) The defects $\hat r$ and $\hat{\bm F}$ live on the vacuum set only. Choosing $\phi=\phi(t)$ shows that the total 
entropy inequality, as well as the energy inequality, hold without any defect; $\hat{\bm F}$ only affects the local 
distribution of the entropy flux in the vacuum region.

(iii) Under assumptions \eqref{1.r} and \eqref{fluxes}, reactions and diffusion are active down to $\rho=0$, but the sequence 
$\vec\zeta_n$ is only weakly compact in $\Omega_T^0$. Indeed, since $\vec\zeta\mapsto r_i(\vec\zeta,\cdot)$ is nonlinear and 
$\vec\zeta\cdot\vec{\bm J}$ is quadratic, the limits cannot be identified there. If $\vec\zeta_n\to\vec\zeta$ a.e.\ in 
$\Omega_T$, then $\hat r=r(\vec\zeta,\vartheta,0)\mathbf 1_{\Omega_T^0}$ and 
$\hat{\bm F}=-\mathbf 1_{\Omega_T^0}\vec\zeta\cdot\vec{\bm J}$, and the defects disappear from the formulation.
This approach is similar to \cite{DDGG20}, where the relative chemical potentials are independent unknowns and 
the reaction rates are independent unknowns in the vacuum region; in the isothermal setting of \cite{DDGG20}, 
the free energy inequality is global, so that no flux defect occurs.
\end{remark}

We impose the following assumptions:
\begin{itemize}
\item Viscosities:
\begin{align*} 
C_{\mu}^1(1+ \vartheta) \leq \lambda_1(\vartheta) \leq C_{\lambda_1}^2(1+ \vartheta), \quad 
0\leq \lambda_2(\vartheta) \leq C_{\lambda_2}^2(1+ \vartheta),
\end{align*}
where the constants are positive and $\mu$ is a Lipschitz continuous and $\lambda$ a continuous function. Our main parameters in the existence analysis are $\gamma>1$ (see the form of the pressure in \eqref{1.p}) and $m>0$ from the form of the heat conductivity
\begin{equation*} 
C_{\kappa}^1(1+\vartheta)^m \leq \kappa (\vartheta) \leq C_{\kappa}^2(1+\vartheta)^m
\end{equation*}
for some $0 <C_{\kappa}^1 < C_{\kappa}^2<\infty$, where $\kappa(\cdot)$ is a continuous function on $\R^+$.

\item Reaction rates: For some {$q_0>2$}, $c_r$, $C_r>0$,
\begin{align}\label{1.r}
  -\sum_{i=1}^Nr_i(\Pi\vec{z},\vartheta,\rho)z_i\ge c_r|\Pi\vec{z}|^{q_0}, \quad
  |r_i(\Pi\vec{z},\vartheta,\rho)|\le C_r(|\Pi\vec{z}|^{\beta_1}
  + \vartheta^{\beta_2} + \rho^{\beta_3})
\end{align}
for $\vec{z}\in\R^N$, $\vartheta>0$, $\rho>0$, where  $\beta_1$, $\beta_2$, $\beta_3$ are positive constants specified below, and $r_i(\cdot,\cdot,\cdot)$ are continuous functions. This condition is fulfilled for the reaction terms used in \cite{DDGG20}, and a concrete example is given in \cite[formula (1.17)]{BJPZ22}.

\item Fluxes: {There are constants $c_{M}$, $C_M >0$ such that for all $\bm{X}_i\in\R^3$ (representing $\na(\mu_i/\vartheta)$) and $\bm{Y}\in\R^3$ (representing $\na\vartheta$),
\begin{equation}\label{fluxes}
\begin{aligned}
  & \sum_{i,j=1}^N M_{ij}\bm{X}_\cdot\bm{X}_j 
  - 2\sum_{i=1}^N M_i\bm{Y}\cdot\bm{X}_i
  + \kappa(\vartheta)\frac{|\bm{Y}|^2}{\vartheta^2}
  \ge c_M \bigg(\bigg|\Pi\vec{\bm{X}}\bigg|^2
  + \frac{(1+\vartheta)^m}{\vartheta^2}|\bm{Y}|^2\bigg), \\
  & |M_{ij} (\vec{\varrho},\vartheta)| + \frac 1\vartheta |M_k(\vec{\varrho},\vartheta)| \leq C_M(\rho^{\beta_4} + \vartheta^{\beta_5}) 
\end{aligned}	
\end{equation}}
for all $\vec{\mu} \in \R^N$, $\vartheta \in \R^+$, $\rho \in \R^+_0$ and $\vec{\varrho} \in \R^N_{0,+}$,
where $i$, $j$, $k \in \{1,2,\dots, N\}$ and $\beta_4$, $\beta_5>0$ will be specified below, $M_{ij}(\cdot,\cdot)$ and $M_i(\cdot,\cdot)$ are continuous functions, and {$\bm{X}=(\bm{X}_1,\ldots,\bm{X}_N)$}.

\item Initial conditions: We assume that $\varrho_i^0 \in L^\gamma (\Omega)$ are non-negative a.e.\ ($i=1,\ldots,N$), $\sqrt{\rho^0} |\bm{v}^0| \in L^2(\Omega)$, $\vartheta^0 \in L^4(\Omega)$ is positive a.e., and $\rho^0\ln\vartheta^0\in L^1(\Omega)$ (so that $\rho^0 s^0\in L^1(\Omega)$).

\item Data: $\bm{b}\in L^\infty(\Omega_T;\R^3)$ and
$\vartheta_0\in L^1((0,T)\times\pa\Omega)$ with $\vartheta_0\ge 0$ a.e.\ on $(0,T)\times\pa\Omega$ (if $\alpha>0$). If, in addition, $\alpha>0$ and $\vartheta_0\ge\underline\vartheta>0$, then also 
$\|1/\vartheta\|_{L^1((0,T)\times\pa\Omega)}\le C$.
\end{itemize}

{
\begin{theorem}[Weak sequential stability]\label{thm.ex}
Let $T>0$ be finite, let the assumptions specified above hold, and let
$$
  \beta_1 <q, \ \beta_2 <m+\frac 83, \
  \beta_3 < \gamma + \min\bigg\{\frac{2\gamma}{3}-1,
  \frac{\gamma}{4}\bigg\}, \
  \beta_4 < \frac{\gamma}{3}, \ \beta_5 <\frac43, \ 
  m> \frac43, \ \gamma \geq \frac95.
$$
Let $(\vec\varrho_n,\bm{v}_n,\vartheta_n)_{n\in\N}$ be a sequence of weak solutions in the sense of Definition~\ref{weak_solution} with initial data $(\vec\varrho^{\,0}_n,\bm{v}^0_n,\vartheta^0_n)$, satisfying the assumptions above, and such that, as $n\to\infty$,
\begin{align*}
  & \varrho_{i,n}^0\to\varrho_i^0 \quad\mbox{strongly in }L^1(\Omega),\ i=1,\ldots,N, \\
  &\rho_n^0\bm{v}_n^0\rightharpoonup\rho^0\bm{v}^0 
  \quad\mbox{weakly in }L^1(\Omega;\R^3), \\
  & \int_\Omega\rho_n^0E_n^0\dx\to\int_\Omega\rho^0E^0\dx, \quad
  \rho_n^0s_n^0\rightharpoonup\rho^0s^0 \quad\mbox{weakly in }L^1(\Omega),
\end{align*}
where $E_n^0,s_n^0$ are computed from $(\vec\varrho^{\,0}_n,\bm{v}^0_n,\vartheta^0_n)$ and $E^0,s^0$ from $(\vec\varrho^{\,0},\bm{v}^0,\vartheta^0)$. Then there exist a subsequence (not relabeled) and functions 
$(\vec\varrho,\bm{v},\vartheta,\vec\zeta)$ such that
\begin{align*}
  & \varrho_{i,n}\to\varrho_i \quad\mbox{strongly in }L^p(\Omega_T)\mbox{ for all }1\le p<\gamma+\Theta,\ i=1,\ldots,N, \\
  & \vartheta_n\to\vartheta \quad\mbox{strongly in }L^p(\Omega_T)\mbox{ for all }1\le p<m+\tfrac 83, \\
  & \bm{v}_n\rightharpoonup\bm{v} \quad\mbox{weakly in }L^2(0,T;W^{1,2}(\Omega;\R^3)), \\
  & \vec\zeta_n\rightharpoonup\vec\zeta \quad\mbox{weakly in }L^2(0,T;W^{1,2}(\Omega;\R^N))\cap L^q(\Omega_T;\R^N), 
  \quad \vec\zeta_n\to\vec\zeta \quad\mbox{a.e.\ in }\Omega_T^+,
\end{align*}
where $\Omega_T^+=\{(t,x)\in\Omega_T:\rho(t,x)>0\}$ with $\rho=\sum_{i=1}^N\varrho_i$. Moreover, $\varrho_i>0$ a.e.\ 
in $\Omega_T^+$ for $i=1,\ldots,N$ (no partial vacuum), and there exist $\hat r\in L^p(\Omega_T;\R^N)$ and 
$\hat{\bm F}\in L^p(\Omega_T;\R^3)$ for some $p>1$, vanishing a.e.\ in $\Omega_T^+$, such that 
$(\vec\varrho,\bm{v},\vartheta,\vec\zeta,\hat r,\hat{\bm F})$ is a weak solution in the sense of 
Definition~\ref{weak_solution} with initial data $(\vec\varrho^{\,0},\bm{v}^0,\vartheta^0)$. 
In particular, if the vacuum set $\Omega_T^0=\Omega_T\setminus\Omega_T^+$ has measure zero, then $\hat r=0$, 
$\hat{\bm F}=0$, and $\vec\zeta=\Pi(\vec\mu(\vec\varrho,\vartheta)/\vartheta)$ a.e.\ in $\Omega_T$.
\end{theorem}
}

{Theorem~\ref{thm.ex} constitutes the main analytical step in the proof of global existence of weak solutions for large data. The approximation procedure combines the techniques of \cite[Chapter 3]{FeNo17} and \cite{BJPZ22}, relying on standard compactness arguments at the earlier stages and arguments analogous to those developed below at the final stages. Given its technical nature and considerable length (even for the simpler Navier--Stokes--Fourier system in \cite{FeNo17}, it takes about 100 pages), we omit the details.}

\begin{remark}\rm 
If we assume additionally that all the molar masses are the same (the vector of number densities is parallel to the vector of partial densities) or if we additionally assume in the pressure the term $\rho^\gamma$ (and modify accordingly all other thermodynamic potentials), the existence (weak compactness) of solutions can be shown for $\gamma > 3/2$. We will comment on this later, when the strong convergence of the sequence of total density is studied; {see Section \ref{sec.convdens}. Observe that the parallel-vector exception and the restriction $\gamma\ge 9/5$ already appeared in \cite{DDGG20}.}
\end{remark}

\subsection{Strategy of the proof}

The proof of Theorem \ref{thm.ex} consists of the following steps:
\begin{itemize}
\item estimates from the energy and entropy inequalities,
\item strong convergence of the temperature, 
\item strong convergence of the total mass density, 
\item strong convergence of the partial densities,
\item {identification of the projected chemical potentials and nonlinear fluxes where $\rho>0$, and passage to the limit on the vacuum set.}
\end{itemize}
We derive in Section \ref{sec.ener} most of the a priori estimates from the total energy and entropy balance inequalities. These estimates are complemented by Bogovskii-type estimates derived from the momentum balance, which provide higher integrability of the total mass density.

In Section \ref{sec.alg}, we develop an algebraic framework that enables us to represent the pressure $p$ as a function of the projected chemical potentials $\vec\zeta$, the total mass density $\rho$, and the temperature $\vartheta$, i.e.\ $p = P(\vec\zeta,\rho,\vartheta)$. Crucially, $P$ is increasing in $\rho$. This algebraic reformulation is essential to prove the strong convergence of the total mass density. 

In Section \ref{sec.comp}, the weak compactness of the sequence of solutions is proved. First, the strong convergence of the temperature is shown by exploiting the entropy inequality, the gradient estimate for the temperature{,} and the div-curl lemma; the thermal radiation contribution in the free energy density $\vartheta^4$ is also crucially exploited in this argument. Next, the strong convergence of the total mass density is verified. The first step in the proof is the inequality
$$
\overline{p T_k(\rho)} \ge \overline{p} \; \overline{T_k(\rho)},
$$
where the bar denotes the weak limit and $T_k$ is a truncation operator. 
This inequality is proved by employing the representation of the pressure $p=P(\vec\zeta,\rho,\vartheta)$ shown in Section 2 together with the renormalized continuity equation and the div-curl lemma. The second step is the {\em effective viscous flux identity} 
$$
\bigg(\frac 43\lambda_1(\vartheta) + \lambda_2(\vartheta)\bigg)
\overline{\Div \bm{v} T_k(\rho)} - \overline{p T_k(\rho)} 
= \bigg(\frac 43\lambda_1(\vartheta) + \lambda_2(\vartheta)\bigg)
\Div \bm{v} \overline{T_k(\rho)} - \overline{p}\, \overline{T_k(\rho)}, 
$$
which is derived in a similar way as in the case of single-species Navier--Stokes--Fourier system. The final step in the proof is again the renormalized continuity equation, which in the end allows us to conclude the strong convergence of the total mass density. We point out that our proof requires an $L^2$ bound for the total mass density, which imposes the restriction $\gamma\geq 9/5$. Indeed, in the case of distinct molar masses, we are currently unable to extend the estimates \`a la Feireisl for the oscillation defect measure without adding a term of the form $\rho^\gamma$ to the free energy density. The main obstacle is the lack of a suitable lower bound for $\pa_\rho P(\vec\zeta,\rho,\vartheta)$ proportional to $\rho^{\gamma-1}$. Finally, the strong convergence of the partial mass densities is proved by employing the div-curl lemma, the uniform bounds on the projected chemical potentials, the strong convergence of total mass density and temperature, and the relation between the projected chemical potentials and the partial mass densities. In the limit, the latter relation only holds outside the vacuum; we also conclude from the bounds on the projected chemical potentials that a partial vacuum cannot occur, namely outside the vacuum region $\Omega_T\cap \{\rho=0\}$, all the partial mass densities are positive.

\subsection{Energy and entropy inequalities}\label{sec.ener}

First, we explain which estimates can be derived from the energy and entropy inequalities. Let 
\begin{align*}
  \rho E = \rho e + \frac12\rho|\bm{v}|^2
  = \frac{n_{\rm tot}^\gamma}{\gamma-1} + c_W\rho\vartheta
  + 3\vartheta^4 + \sum_{i=1}^N n_i\ln n_i + \frac12\rho|\bm{v}|^2
\end{align*}
be the total energy. The total energy inequality becomes
\begin{align*}
  \int_\Omega\rho E\dx\Big|_0^t 
  + \alpha\int_0^t\int_{\pa\Omega}\vartheta\dd S\dd\tau
  \leq \alpha\int_0^t\int_{\pa\Omega}\vartheta_0\dd S\dd\tau
  + \int_0^t\int_\Omega \rho\bm{b}\cdot\bm{v}\dx\dd\tau.
\end{align*}
Taking into account that the $L^\infty(0,\infty;L^1(\Omega))$ norm of $\rho$ is bounded (total mass conservation, which follows from the continuity equation), applying Young's inequality to the last term of the previous inequality {(using $\bm{b}\in L^\infty$)}, {taking into account $n_i\ln n_i\ge -e^{-1}$, and applying} Gronwall's lemma, we obtain the following bounds for any $T>0$:
\begin{align*}
  \sum_{i=1}^N\|\varrho_i\|_{L^\infty(0,T;L^\gamma(\Omega))}
  &+ \|\rho\|_{L^\infty(0,T;L^\gamma(\Omega))}
  + \|\vartheta\|_{L^\infty(0,T;L^4(\Omega))} 
  + \|\rho\vartheta\|_{L^\infty(0,T;L^1(\Omega))} \\
  &+ \|\sqrt\rho\bm{v}\|_{L^\infty(0,T;L^2(\Omega))}
  + \alpha\|\vartheta\|_{L^1((0,T)\times\pa\Omega)} \le C,
\end{align*}
where $C>0$ only depends on the given data. Additional estimates are derived from the entropy inequality (cf.\ \eqref{entropy_ineq_weak}), where we use as a test function $\phi=1$ on $[0,t]$, nonincreasing in $[t,T]$, and with zero value in some left neighbourhood of $T$:
\begin{align}\label{2.ei}
  \int_0^t\int_\Omega&\bigg(
  -\sum_{i=1}^N\bm{J}_i\cdot\na\bigg(\frac{\mu_i}{\vartheta}\bigg)
  + \bm{Q}\cdot\na\bigg(\frac{1}{\vartheta}\bigg)
  + \frac{1}{\vartheta}\mathbb{S}:\na\bm{v} 
  - \sum_{i=1}^N r_i\frac{\mu_i}{\vartheta}\bigg)\dx\dd\tau \\
  &\le -\int_\Omega\rho^0 s^0\dx
  + \alpha\int_0^T\int_{\pa\Omega}
  \frac{\vartheta-\vartheta_0}{\vartheta} \psi \dd S\dd\tau - \int_0^T \int_\Omega \rho s \partial_t \psi \dx\dd\tau. \nonumber 
\end{align}
Note that the last term on the right-hand side is controlled by the bounds from the energy inequality, except for the term $-c_W\rho\ln\vartheta\,\pa_t\psi$ in the situation when $\vartheta <1$. However, this term is non-positive (recall that $\partial_t \psi \leq 0$ in $[t,T]$) and we may transfer it to the left-hand side. We insert definition \eqref{1.J} of the fluxes $\bm{J}_i$ and definition \eqref{1.Q} of the heat flux $\bm{Q}$:
\begin{align*}
  \int_0^t\int_\Omega&\bigg(
  \sum_{i,j=1}^N M_{ij}\na\bigg(\frac{\mu_i}{\vartheta}\bigg)
  \cdot\na\bigg(\frac{\mu_j}{\vartheta}\bigg)
  - 2\sum_{i=1}^N M_i\na\bigg(\frac{1}{\vartheta}\bigg)
  \cdot\na\bigg(\frac{\mu_i}{\vartheta}\bigg)
  + \kappa(\vartheta)\frac{|\na\vartheta|^2}{\vartheta^2}
  \bigg)\dx\dd\tau \\
  &+ \int_0^t\int_\Omega\bigg(\frac{1}{\vartheta}\mathbb{S}:\na\bm{v} 
  - \sum_{i=1}^N r_i\frac{\mu_i}{\vartheta}\bigg)\dx\dd\tau
  + \alpha\int_0^t\int_{\pa\Omega}\frac{\vartheta_0}{\vartheta}
  \dd S\dd\tau \le C,
\end{align*}
where $C>0$ only depends on the given data. By assumption \eqref{fluxes}, the first integrand can be estimated from below by
\begin{align*}
  \sum_{i,j=1}^N & M_{ij}\na\bigg(\frac{\mu_i}{\vartheta}\bigg)
  \cdot\na\bigg(\frac{\mu_j}{\vartheta}\bigg)
  - 2\sum_{i=1}^N M_i\na\bigg(\frac{1}{\vartheta}\bigg)
  \cdot\na\bigg(\frac{\mu_i}{\vartheta}\bigg)
  + \kappa(\vartheta)\frac{|\na\vartheta|^2}{\vartheta^2} \\
  &\ge C\bigg(\bigg|\Pi\na\bigg(\frac{\vec\mu}{\vartheta}\bigg)\bigg|^2
  + \frac{(1+\vartheta)^m}{\vartheta^2}|\na\vartheta|^2\bigg).
\end{align*}
Moreover, by assumption \eqref{1.r} {and since $\sum_{i=1}^N r_i=0$ (so that $\sum_i r_i\mu_i/\vartheta = \sum_i r_i(\Pi(\vec\mu/\vartheta))_i$)}, we have
\begin{align*}
  -\sum_{i=1}^N r_i\frac{\mu_i}{\vartheta}
  \ge C\bigg|\Pi\bigg(\frac{\vec\mu}{\vartheta}\bigg)\bigg|^{q_0}
\end{align*}
for some $q_0>2$. We deduce from Korn's inequality and from the choice of the boundary conditions that
\begin{align*}
  \int_\Omega \frac{1}{\vartheta}\mathbb{S}:\na\bm{v} \dx
  \ge C\|\bm{v}\|_{H^1(\Omega)}^2. 
\end{align*}
This inequality follows directly for homogeneous Dirichlet boundary conditions and slightly more involved in the case of the Navier boundary condition and domains which are not axially symmetric. Finally, for axially symmetric domains, we have
\begin{align*}
\int_\Omega \rho |\bm{v}|^2 \dx +   \int_\Omega \frac{1}{\vartheta}\mathbb{S}:\na\bm{v} \dx
  \ge C\|\bm{v}\|_{H^1(\Omega)}^2. 
\end{align*}

Putting these inequalities together, we conclude from the entropy inequality and the estimates above that
\begin{align*}
  \bigg\|\Pi\na\bigg(\frac{\vec\mu}{\vartheta}\bigg)
  \bigg\|_{L^2(\Omega_T)}
  &+ \bigg\|\Pi\bigg(\frac{\vec\mu}{\vartheta}\bigg)
  \bigg\|_{L^q(\Omega_T)}
  + \|\na\ln\vartheta\|_{L^2(\Omega_T)} \\
  &+ \|\vartheta\|_{L^m(0,T;L^{3m}(\Omega))}     +\|\na\vartheta^{m/2}\|_{L^2(\Omega_T)}
  + \|\bm{v}\|_{L^2(0,T;H^1(\Omega))} \le C,
\end{align*}
where we have set $\Omega_T=(0,T)\times\Omega$. 

Concerning the temperature, we combine the estimate from the energy inequality with the embedding theorem to obtain, additionally for $m > \frac 43$,
\begin{equation} \label{est_temp}
\|\vartheta\|_{L^r(0,T;L^q(\Omega))} \leq C,
\end{equation}
where $(3m-4)/r + 12/q =3$, $q\in [4,3m]$, $r{\in[m,\infty]}$. This follows directly by interpolation {between $L^\infty(0,T;L^4(\Omega))$ and $L^m(0,T;L^{3m}(\Omega))$. In particular, choosing $r=q$, we have $\|\vartheta\|_{L^{m+8/3}(\Omega_T)}\le C$.}

Next we deal with estimates of the total density. We use in the momentum equation the test function
$$
\bm{\varphi}:= \mathcal B\bigg(\rho^\Theta - \frac{1}{|\Omega|} \int_\Omega \rho^\Theta \dx\bigg),
$$
where $\mathcal B$ is {a bounded linear right inverse of the divergence operator}, usually called the Bogovskii operator. It is continuous from $L^p_0(\Omega)$ to $W^{1,p}_0(\Omega)$, $1<p<\infty$, where the zero in $L^p_0$ means the zero mean value.

We need to determine the restrictions coming from the convective term (the time derivative term gives the same restriction, {after using the renormalized continuity equation for $\rho^\Theta$}) and from the stress tensor.
$$
\int_0^T \int_\Omega \rho |\bm{v}|^2 |\nabla \bm{\varphi}| \dx\dt \leq \|\rho\|_{L^\infty(0,T;L^\gamma(\Omega))}^{1+\Theta} \|\bm{v}\|_{L^2(0,T;L^6(\Omega))}^2 
$$
provided
$$
\frac 13 + \frac 1\gamma + \frac \Theta \gamma \leq 1,
$$
i.e., $\Theta \leq 2\gamma/3 - 1$. Next, we have
$$
\int_0^T \int_\Omega  |\mathbb{S} (\vartheta,\nabla \bm{v}):\nabla \bm{\varphi}|\dx\dt \leq C\big(1+\|\vartheta\|_{L^\infty(0,T;L^{4}(\Omega))}{\big)} \|\nabla \bm{v}\|_{L^2(\Omega_T)} \|\rho\|_{L^\infty(0,T;L^\gamma(\Omega))}^\Theta
$$
which requires 
$$
\frac 14 + \frac 12 + \frac \Theta\gamma \leq 1,
$$
i.e., $\Theta \leq \gamma/4$. Then
\begin{equation*}
\|\rho\|_{L^{\gamma +\Theta}(\Omega_T)}\leq C, \qquad \Theta \leq \min\bigg\{\frac 14 \gamma, \frac 23 \gamma -1\bigg\}, \quad \gamma > \frac 32.
\end{equation*}

Note that for $\gamma \leq 12/5$, the term $2\gamma/3 - 1$ is more restrictive, while for $\gamma > 12/5$, the term $\frac \gamma/4$ becomes more restrictive. However, for large $m$ we can use estimate \eqref{est_temp} of the temperature, if needed. {For $\gamma\ge 9/5$, we have $\gamma+\Theta\ge 2$ (with equality for $\gamma=9/5$, $\Theta=1/5$), i.e.\ $\rho\in L^2(\Omega_T)$.}

\section{Algebraic relations}\label{sec.alg}

In this section, we present some algebraic relations between the variables. First, we show that the mapping $\vec{F}$: $\vec\varrho\mapsto(\rho,\vec\zeta)$, with
\begin{align*}
  \rho = \sum_{i=1}^N\varrho_i, \quad 
  \vec\zeta = \Pi\bigg(\frac{\vec\mu}{\vartheta}\bigg) = \frac 1 \vartheta  \Pi (\vec{\mu}) \in
  \mathrm{span}\{\vec{1}\}^\perp,
\end{align*}
is invertible for any given value $\vartheta>0$. This is the central result, which allows us to represent the pressure as a function of the total density, the projections of the chemical potentials, and the temperature, and to prove important estimates on this function later; this is the role of the other two results in this section. Recall that by \eqref{1.mu}, the chemical potentials $\mu_i$ are functions of $\vec\varrho$ and $\vartheta$. To simplify the notation, we set $h_\vartheta(\vec\varrho) := \rho\psi(\vec\varrho,\vartheta)$. The function $h_\vartheta$ is strictly convex. We also set $\R_+=(0,\infty)$. {The following result is related to \cite[Corollary 8.3]{DDGG20}.}

\begin{lemma}[Global invertibility]\label{lem.inv}
Let the free energy be given by \eqref{1.psi} and the chemical potential be defined by \eqref{1.mu}. For any fixed $\vartheta>0$, the mapping
\begin{align*}
  \vec{F}(\vec{\varrho}):\R_+^N\to\R_+\times \mathrm{span}\{\vec{1}\}^\perp,
  \quad \vec\varrho \mapsto(\rho,\vec\zeta),
\end{align*}
is globally invertible on $\R_+\times \mathrm{span}\{\vec{1}\}^\perp$. Moreover, the inverse is a $C^1$-mapping.
\end{lemma}

\begin{proof}
The proof is based on the {inverse} function theorem, the strict monotonicity of $\na_{\vec\varrho}h_\vartheta$, and a {minimization} argument. To this end, we observe that by definition of the chemical potential, $\vec\mu(\vec\varrho,\vartheta) = \na_{\vec\varrho}(\rho\psi)(\vec\varrho,\vartheta) = \na_{\vec\varrho}h_\vartheta(\vec\varrho)$. Let $\vartheta>0$ be fixed and define $\vec{F}$: $\R_+^N\to\R_+\times\mathrm{span}\{\vec{1}\}^\perp$ by 
\begin{align*}
  \vec{F}(\vec\varrho) = (\rho,\vec\zeta) 
  = \bigg(\sum_{i=1}^N\varrho_i, \Pi\bigg(\frac{\vec\mu(\vec\varrho,\vartheta)}{\vartheta}\bigg)\bigg).
\end{align*}
We claim that the Jacobian $\mathbb{J}\in\R^{(N+1)\times N}$ of $\vec{F}$ has rank $N$, which allows us to apply the inverse function theorem. Indeed, we deduce from
\begin{align*}
  \frac{\pa\rho}{\pa\varrho_i} = 1\ \mbox{for }i=1,\ldots,N, \quad
  \na_{\vec\varrho}\Pi \bigg(\frac{\vec\mu}{\vartheta}\bigg)
  = \frac{1}{\vartheta}\Pi\na_{\vec\varrho}\vec\mu(\vec\varrho,\vartheta)
  =  \frac{1}{\vartheta}\Pi(\na_{\vec\varrho}^2 
  h_\vartheta(\vec\varrho))
\end{align*}
that $\mathbb{J}$ becomes, by definition of the projection $\Pi$,
\begin{align*}
  \mathbb{J} = \begin{pmatrix}
  1\cdots 1 \\
  \vartheta^{-1}\na_{\vec\varrho}(\mu_1 - N^{-1}\sum_{k=1}^N\mu_k) \\
  \vdots \\
  \vartheta^{-1}\na_{\vec\varrho}(\mu_N - N^{-1}\sum_{k=1}^N\mu_k)
  \end{pmatrix}.
\end{align*}
Since $\sum_{i=2}^{N+1} J_{ij}=0$ for $j=1,\ldots,N$, we can remove the last row, and it is sufficient to show that the reduced $N\times N$ matrix
\begin{align*}
  \mathbb{J}_R = \begin{pmatrix}
  1\cdots 1 \\
  \vartheta^{-1}\na_{\vec\varrho}(\mu_1 - N^{-1}\sum_{k=1}^N\mu_k) \\
  \vdots \\
  \vartheta^{-1}\na_{\vec\varrho}(\mu_{N-1} - N^{-1}\sum_{k=1}^N\mu_k)
  \end{pmatrix}
\end{align*}
is regular, i.e., it is enough to prove that zero is not an eigenvalue of $\mathbb{J}_R$. Assume by contradiction that there exists a non-zero vector $\vec\xi\in\R^N$ such that $\mathbb{J}_R\vec\xi=\vec{0}$. This implies that 
\begin{align*}
  \sum_{i=1}^N\xi_i=0, \quad
  \frac{1}{\vartheta}\na_{\vec\varrho}
  \bigg(\mu_{j} - \frac{1}{N}\sum_{k=1}^N\mu_k\bigg)\cdot \vec{\xi} = 0
  \quad\mbox{for }j=1,\ldots,N-1.
\end{align*}
Consequently, we also have
\begin{align*}
  \frac{1}{\vartheta}\na_{\vec\varrho}
  \bigg(\mu_{N} - \frac{1}{N}\sum_{k=1}^N\mu_k\bigg)\cdot \vec{\xi} = 0.
\end{align*}
Together with $\sum_{i=1}^N\xi_i=0$, this shows that
\begin{align*}
  0 &= \vec\xi^{\,T}\begin{pmatrix}
  \vartheta^{-1}\na_{\vec\varrho}(\mu_1 - N^{-1}\sum_{k=1}^N\mu_k) \\
  \vdots \\
  \vartheta^{-1}\na_{\vec\varrho}(\mu_{N} - N^{-1}\sum_{k=1}^N\mu_k)
  \end{pmatrix}\vec\xi \\
  &= \frac{1}{\vartheta}\sum_{i,j=1}^N\frac{\pa\mu_i}{\pa\varrho_j}
  \xi_i\xi_j - \frac{1}{N}\frac{1}{\vartheta}\sum_{i=1}^N\xi_i
  \sum_{j=1}^N\xi_j\frac{\pa}{\pa\varrho_j}\bigg(\sum_{k=1}^N\mu_k\bigg) \\
  &= \frac{1}{\vartheta}\sum_{i,j=1}^N\frac{\pa\mu_i}{\pa\varrho_j}
  \xi_i\xi_j
  = \frac{1}{\vartheta}\vec\xi^{\, T}\big(\na_{\vec\varrho}^2
  h_\vartheta(\vec\varrho)\big)\vec\xi > 0,
\end{align*}
which is a contradiction. We conclude that the mapping $\vec\varrho\mapsto(\rho,\vec\zeta)$ is {locally} invertible {with $C^1$ (in fact $C^\infty$) local inverses, by the inverse function theorem and the smoothness of $h_\vartheta$}.

{It remains to prove the global invertibility. Let $\vec\varrho,\vec\varrho^{\,\prime}\in\R_+^N$ satisfy $\vec F(\vec\varrho)=\vec F(\vec\varrho^{\,\prime})$. Then $\sum_i\varrho_i=\sum_i\varrho_i'$ and $\Pi(\vec\mu(\vec\varrho,\vartheta)-\vec\mu(\vec\varrho^{\,\prime},\vartheta))=0$, i.e.\ $\vec\mu(\vec\varrho,\vartheta)-\vec\mu(\vec\varrho^{\,\prime},\vartheta)=\lambda\vec{1}$ for some $\lambda\in\R$. Consequently,
$$
\big(\na_{\vec\varrho}h_\vartheta(\vec\varrho)-\na_{\vec\varrho}h_\vartheta(\vec\varrho^{\,\prime})\big)\cdot(\vec\varrho-\vec\varrho^{\,\prime})
= \lambda\,\vec{1}\cdot(\vec\varrho-\vec\varrho^{\,\prime}) = \lambda\bigg(\sum_{i=1}^N\varrho_i-\sum_{i=1}^N\varrho_i'\bigg)=0,
$$
and the strict convexity of $h_\vartheta$ (more precisely, strict monotonicity of its gradient) yields $\vec\varrho=\vec\varrho^{\,\prime}$. Thus $\vec F$ is injective, and its inverse is $C^1$ on the range of $\vec F$.}

It remains to verify that the range of $\vec{F}$ is indeed $\R_+\times \mathrm{span}\{\vec{1}\}^\perp$. To see it, let us consider the following minimization problem. For a fixed $\vec{\zeta} \in {\rm span}\, \{\vec{1}\}^\perp$ and $R>0${,} we look for
$$
\min_{\{z_i >0, \, \sum_{i=1}^N z_i =R\}} \big(h_\vartheta(\vec{z}) - {\vartheta}\vec{\zeta}\cdot \vec{z}\big).
$$
{Since $h_\vartheta$ extends continuously to the closure $U:=\{z_i\ge 0,\,\sum_{i=1}^N z_i=R\}$ (recall that $s\ln s\to 0$ as $s\to 0$) and this set is compact}, the minimum of $h_\vartheta(\vec{z}) - {\vartheta}\vec\zeta\cdot\vec z$ on $U$ exists.
However, the minimum is attained in the set $\{z_i >0, \sum_{i=1}^N z_i = R\}$. In fact, if the point of minimum $\vec{Z}$ satisfies $Z_i=0$ for some $i\in\{1,\ldots,N\}$, then by choosing $k\in\{1,\ldots,N\}$ such that $Z_k>0${,} we deduce from the minimality that
	$$
	\frac{\dd}{\dd\tau}h_\vartheta\big(\vec{Z} + \tau(\vec{e}^{\,(i)}-\vec{e}^{\,(k)})\big)\big|_{\tau=0^+}
	\geq \vartheta(\zeta_i - \zeta_k),
	$$
	which cannot be the case since $\mu_i = \pa_{\varrho_i}h_\vartheta\to -\infty$ when $\varrho_i\to 0$ (see \eqref{1.mu}){, while $\pa_{\varrho_k}h_\vartheta(\vec Z)$ is finite; hence the left-hand side equals $-\infty$}.
Thus, there exists $\lambda \in \R$ such that
$$
\nabla_{\vec{z}} h_\vartheta(\vec{z}) - \vartheta\vec{\zeta} - \lambda \vec{1} =0.
$$
We infer that for any $\vec{\zeta}\in{\mathrm{span}\{\vec{1}\}^\perp}$ and $R>0$ there exists $\vec{z} \in  \{z_i >0, \sum_{i=1}^N z_i =R\}$ such that {$\vec{\zeta} = \vartheta^{-1}\Pi(\vec{\mu}) = \vartheta^{-1}\Pi \big(\nabla_{\vec{z}} h_\vartheta (\vec{z})\big)$}.
\end{proof}

Relation \eqref{1.p} shows that the pressure is a function of the density vector $\vec\varrho$ and temperature $\vartheta$. By Lemma \ref{lem.inv} it can be formulated as a function of $\Pi(\vec\mu/\vartheta)$, $\rho$, and $\vartheta$. We now show several properties of this function {(also see \cite[Lemma 8.4]{DDGG20})}. 

\begin{lemma}[Representation of the pressure]\label{lem.press}
Let $\HH_\vartheta(\vec\varrho) := \na_{\vec\varrho}^2h_\vartheta(\vec\varrho)$ be the Hessian of $h_\vartheta(\vec\varrho)$. The pressure defined in \eqref{1.p} admits the representation
\begin{align}\label{2.P} 
  p(\vec\varrho,\vartheta) 
  = P\bigg(\Pi\bigg(\frac{\vec\mu}{\vartheta}\bigg),
  \rho,\vartheta\bigg),
\end{align}
where $\vec\mu$ is defined in \eqref{1.mu} and $P$: ${\mathrm{span}\{\vec{1}\}^\perp}\times\R_+^2\to\R$ is a smooth function satisfying $\pa_\rho P(\vec\zeta,\rho,\vartheta)$ $>0$. In addition, the partial derivatives of $P$ are given by
\begin{align}
  D_{\vec\zeta} P(\vec\zeta,\rho,\vartheta)[\vec\eta]
  &= \vartheta\vec\eta\cdot\bigg(\vec\varrho
  - \rho\frac{\HH_\vartheta(\vec\varrho)^{-1}\vec{1}}{
  \vec{1}^T \HH_\vartheta(\vec\varrho)^{-1}\vec{1}}\bigg), 
  \label{2.DPzeta} \\
  \pa_\rho P(\vec\zeta,\rho,\vartheta)
  &= \frac{\rho}{\vec{1}^T \HH_\vartheta(\vec\varrho)^{-1}
  \vec{1}}, \label{2.DPrho} \\ 
  \pa_\vartheta P(\vec\zeta,\rho,\vartheta)
  &= \pa_\vartheta p(\vec\varrho,\vartheta)
  + \frac{\vec\mu}{\vartheta}\cdot
  \bigg(\vec\varrho
  - \rho\frac{\HH_\vartheta(\vec\varrho)^{-1}\vec{1}}{
  \vec{1}^T \HH_\vartheta(\vec\varrho)^{-1}\vec{1}}\bigg),
  \label{2.DPtheta}
\end{align}
for all $\rho>0$, $\vartheta>0$, and $\vec\zeta$, $\vec\eta\in\mathrm{span}\{\vec{1}\}^\perp$, where $D_{\vec\zeta} P(\vec\zeta,\rho,\vartheta)[\vec\eta]$ denotes the Gateaux derivative of $P$ with respect to $\vec\zeta$ in the direction $\vec\eta$. 
\end{lemma}

\begin{proof}
By Lemma \ref{lem.inv}, the density vector can be expressed as a function of $(\vec\zeta,\rho,\vartheta)$ such that
\begin{align*}
  p(\vec\varrho,\vartheta) 
  = p\big(\vec\varrho(\vec\zeta,\rho,\vartheta),\vartheta\big)
  =: P(\vec\zeta,\rho,\vartheta),
\end{align*}
where $\vec{\zeta} = \Pi(\vec{\mu}/\vartheta)$.
It remains to prove the formulas for the partial derivatives of $P$. We compute first the derivative of $P$ with respect to $\rho$. Let $(\vec\zeta,\vartheta)$ be fixed. By definitions \eqref{1.mu} and \eqref{1.p}, we have
\begin{align}\label{2.mup}
  \vec\mu = \vec\mu(\vec\varrho,\vartheta) 
  = \na_{\vec\varrho}h_\vartheta(\vec\varrho), \quad
  p(\vec\varrho,\vartheta) = 
  \na_{\vec\varrho}h_\vartheta(\vec\varrho)\cdot\vec\varrho
  - h_\vartheta(\vec\varrho).
\end{align}
Therefore,
\begin{align}\label{2.aux0}
  \pa_\rho P(\vec\zeta,\rho,\vartheta)
  = \pa_\rho p(\vec\varrho(\vec\zeta,\rho,\vartheta),\vartheta)
  = \HH_\vartheta(\vec\varrho)\vec\varrho\cdot\pa_\rho\vec\varrho.
\end{align}
The vector $\pa_\rho\vec\varrho$ is obtained by differentiating the implicit system
\begin{align}\label{2.pi}
  \sum_{i=1}^N\varrho_i(\vec\zeta,\rho,\vartheta) = \rho, \quad
  \Pi\bigg(\frac{1}{\vartheta}
  \vec\mu\big(\vec\varrho(\vec\zeta,\rho,\vartheta),
  \vartheta\big)\bigg) = \vec\zeta,
\end{align}
giving
\begin{align}\label{2.aux}
  \sum_{i=1}^N\pa_\rho \varrho_i = \pa_\rho\rho = 1, \quad
  \Pi\bigg(\frac{1}{\vartheta}\HH_\vartheta(\vec\varrho)
  \pa_\rho\vec\varrho\bigg) = \pa_\rho\vec\zeta = 0.
\end{align}
Since $\Pi$ is the orthogonal projection onto $\mathrm{span}\{\vec{1}\}^\perp$, the last identity shows that there exists $\lambda_1=\lambda_1(\vec\varrho,\vartheta)$ such that $\HH_\vartheta(\vec\varrho)\pa_\rho\vec\varrho = \lambda_1(\vec\varrho,\vartheta)\vec{1}$. This yields the expression $\pa_\rho\vec\varrho = \lambda_1(\vec\varrho,\vartheta) \HH_\vartheta(\vec\varrho)^{-1}\vec{1}$. The function $\lambda_1(\vec\varrho,\vartheta)$ can be determined by multiplying the previous expression by $\vec{1}$ and by using the first identity in \eqref{2.aux},
\begin{align*}
  \lambda_1(\vec\varrho,\vartheta)
  = \frac{\pa_\rho\vec\varrho\cdot\vec{1}}{
  \vec{1}^T\HH_\vartheta(\vec\varrho)^{-1}\vec{1}}
  = \frac{1}{\vec{1}^T\HH_\vartheta(\vec\varrho)^{-1}\vec{1}},
\end{align*}
which shows that
\begin{align*}
  \pa_\rho\vec\varrho 
  = \frac{\HH_\vartheta(\vec\varrho)^{-1}\vec{1}}{
  \vec{1}^T\HH_\vartheta(\vec\varrho)^{-1}\vec{1}}.
\end{align*}
We substitute this expression into \eqref{2.aux0}:
\begin{align*}
  \pa_\rho P(\vec\zeta,\rho,\vartheta)
  = \frac{(\HH_\vartheta(\vec\varrho)\vec\varrho)
  \cdot (\HH_\vartheta(\vec\varrho)^{-1}\vec{1})}{
  \vec{1}^T\HH_\vartheta(\vec\varrho)^{-1}\vec{1}}
  = \frac{\vec\varrho^T\HH_\vartheta(\vec\varrho)^T
  \HH_\vartheta(\vec\varrho)^{-1}\vec{1}}{
  \vec{1}^T\HH_\vartheta(\vec\varrho)^{-1}\vec{1}}
  = \frac{\rho}{\vec{1}^T\HH_\vartheta(\vec\varrho)^{-1}\vec{1}},
\end{align*}
which proves \eqref{2.DPrho}. 

Next, we compute the derivative of $P$ with respect to $\vec\zeta$ in the direction of $\vec\eta\in\mathrm{span}\{\vec{1}\}^\perp$. We find that 
\begin{align}\label{2.DP}
  D_{\vec\zeta} P(\vec\zeta,\rho,\vartheta)[\vec\eta]
  = \na_{\vec\varrho}p\big(\vec\varrho(\vec\zeta,\rho,\vartheta),
  \vartheta\big)\cdot D_{\vec\zeta}\vec\varrho(\vec\zeta,\rho,\vartheta)
  [\vec\eta]. 
\end{align}
The derivative $\na_{\vec\varrho}p$ can be computed directly by differentiating the second identity in \eqref{2.mup}:
\begin{align}\label{2.nap}
  \na_{\vec\varrho}p(\vec\varrho,\vartheta)
  = \na_{\vec\varrho}\big(\vec\mu(\vec\varrho,\vartheta)
  \cdot\vec\varrho - h_\vartheta(\vec\varrho)\big)
  = \na_{\vec\varrho}\big(\na_{\vec\varrho}h_\vartheta(\vec\varrho)
  \cdot\vec\varrho - h_\vartheta(\vec\varrho)\big)
  = \HH_\vartheta(\vec\varrho)\vec\varrho.
\end{align}
To calculate the directional derivative $D_{\vec\zeta} \vec{\varrho}(\vec\zeta,\rho,\vartheta)[\vec\eta]$, we differentiate the second expression in \eqref{2.pi} in the direction $\vec\eta$, multiply the result by $\vartheta$, and use the definition $\vec\mu=\na_{\vec\varrho}h_\vartheta$:
\begin{align*}
  \Pi\big(\HH_\vartheta(\vec\varrho(\vec\zeta,\rho,\vartheta))
  D_{\vec\zeta}\vec\varrho(\vec\zeta,\rho,\vartheta)[\vec\eta]\big)
  = \vartheta\vec\eta\in\mathrm{span}\{\vec{1}\}^\perp.
\end{align*}
Hence, there exists a scalar function $\lambda_2 = \lambda_2(\vec\zeta,\rho,\vec\eta,\vartheta)$ such that
\begin{align*}
  \HH_\vartheta\big(\vec\varrho(\vec\zeta,\rho,\vartheta)\big)
  D_{\vec\zeta}\vec\varrho(\vec\zeta,\rho,\vartheta)[\vec\eta]
  = \vartheta\vec\eta + \lambda_2\vec{1}.
\end{align*}
We infer that
\begin{align*}
  D_{\vec\zeta}\vec\varrho(\vec\zeta,\rho,\vartheta)[\vec\eta]
  = \HH_\vartheta(\vec\varrho(\vec\zeta,\rho,\vartheta))^{-1}
  (\vartheta\vec\eta + \lambda_2\vec{1}).
\end{align*}
We determine $\lambda_2$ by multiplying this expression by $\vec{1}$ and using the identity $\vec\varrho(\vec\zeta,\rho,\vartheta) \cdot\vec{1}=\rho$, which implies that $D_{\vec\zeta}\vec\varrho[\vec\eta]\cdot\vec 1=0$, i.e.,
\begin{align}\label{2.c}
  \lambda_2 = -\vartheta\frac{\vec{1}^T\HH_\vartheta(\vec\varrho)^{-1}
  \vec\eta}{\vec{1}^T\HH_\vartheta(\vec\varrho)^{-1}\vec{1}}.
\end{align}
Thus, together with \eqref{2.nap}, we conclude from \eqref{2.DP} that
\begin{align*}
  D_{\vec\zeta} P(\vec\zeta,\rho,\vartheta)[\vec\eta]
  = \big(\HH_\vartheta(\vec\varrho)\vec\varrho\big)\cdot
  \big(\HH_\vartheta(\vec\varrho)^{-1}
  (\vartheta\vec\eta + \lambda_2\vec{1})\big)
  = \vec\varrho\cdot (\vartheta\vec\eta + \lambda_2\vec{1}).
\end{align*}
Inserting expression \eqref{2.c} for $\lambda_2$ yields \eqref{2.DPzeta}.

Finally, we compute the derivative with respect to $\vartheta$, using the chain rule:
\begin{align}\label{2.Ptheta}
  \pa_\vartheta P(\vec\zeta,\rho,\vartheta)
  = \pa_\vartheta p\big(\vec\varrho(\vec\zeta,\rho,\vartheta),
  \vartheta\big) = \pa_\vartheta p(\vec\varrho,\vartheta)
  + \na_{\vec\varrho} p(\vec\varrho,\vartheta)
   \cdot\pa_\vartheta\vec\varrho(\vec\zeta,\rho,\vartheta).
\end{align}
It remains to determine $\pa_\vartheta\vec\varrho(\vec\zeta,\rho,\vartheta)$. We differentiate the second identity in \eqref{2.pi} with respect to $\vartheta$:
\begin{align*}
  \Pi\bigg(\frac{1}{\vartheta}\HH_\vartheta(\vec\varrho)
  \pa_\vartheta\vec\varrho {{}+ \frac{1}{\vartheta}\pa_\vartheta\vec\mu(\vec\varrho,\vartheta)} - \frac{\vec\mu(\vec\varrho,\vartheta)}{\vartheta^2}
  \bigg) = 0.
\end{align*}
{By \eqref{1.mu}, $\pa_\vartheta\mu_i(\vec\varrho,\vartheta) = -c_W(\ln\vartheta+1)+\ln\rho+1$ does not depend on $i$, i.e.\ $\pa_\vartheta\vec\mu\in\mathrm{span}\{\vec1\}$ and $\Pi(\pa_\vartheta\vec\mu)=0$. Therefore,}
\begin{align*}
  {\Pi\bigg(\frac{1}{\vartheta}\HH_\vartheta(\vec\varrho)\pa_\vartheta
  \vec\varrho - \frac{\vec\mu(\vec\varrho,\vartheta)}{\vartheta^2}
  \bigg) = 0.}
\end{align*}
Consequently, there exists $\lambda_3=\lambda_3(\vec\varrho,\vartheta)$ such that
\begin{align*}
  \HH_\vartheta(\vec\varrho)\pa_\vartheta\vec\varrho 
  = \frac{\vec\mu(\vec\varrho,\vartheta)}{\vartheta} 
  + \lambda_3\vec{1}, \quad \mbox{giving}\quad
  \pa_\vartheta\vec\varrho = \HH_\vartheta(\vec\varrho)^{-1}
  \bigg(\frac{\vec\mu(\vec\varrho,\vartheta)}{\vartheta} 
  + \lambda_3\vec{1}\bigg).
\end{align*}
We determine $\lambda_3$ by multiplication with $\vec{1}$. Since $\pa_\vartheta\vec\varrho\cdot\vec{1} = \pa_\vartheta(\vec\varrho\cdot\vec{1}) = \pa_\vartheta\rho = 0$, we find that 
\begin{align*}
  \lambda_3 = -\frac{1}{\vartheta}
  \frac{\vec{1}^T\HH_\vartheta(\vec\varrho)^{-1}\vec\mu}{
  \vec{1}^T \HH_\vartheta(\vec\varrho)^{-1}\vec{1}}.
\end{align*}
Thus, we deduce from \eqref{2.Ptheta} and \eqref{2.nap} that
\begin{align*}
  \pa_\vartheta P(\vec\zeta,\rho,\vartheta)
  &= \pa_\vartheta p(\vec\varrho,\vartheta)
  + \big(\HH_\vartheta(\vec\varrho)\vec\varrho\big)
  \cdot \HH_\vartheta(\vec\varrho)^{-1}
  \bigg(\frac{\vec\mu}{\vartheta} 
  + \lambda_3\vec{1}\bigg) \\
  &= \pa_\vartheta p(\vec\varrho,\vartheta)
  + \vec\varrho\cdot\bigg(\frac{\vec\mu}{\vartheta} 
  - \frac{1}{\vartheta}
  \frac{\vec{1}^T\HH_\vartheta(\vec\varrho)^{-1}\vec\mu}{
  \vec{1}^T \HH_\vartheta(\vec\varrho)^{-1}\vec{1}}\vec{1}\bigg),
\end{align*}
and because of $\vec\varrho\cdot\vec{1}=\rho$, we obtain \eqref{2.DPtheta}, finishing the proof.
\end{proof}

{We note that the vector $\vec w:=\vec\varrho-\rho\,\HH_\vartheta^{-1}\vec 1/(\vec 1^T\HH_\vartheta^{-1}\vec 1)$ appearing in \eqref{2.DPzeta} and \eqref{2.DPtheta} satisfies $\vec 1\cdot\vec w=0$. Hence $(\vec\mu/\vartheta)\cdot\vec w=\Pi(\vec\mu/\vartheta)\cdot\vec w=\vec\zeta\cdot\vec w$, and \eqref{2.DPtheta} can be written as
\begin{equation*}
  \pa_\vartheta P(\vec\zeta,\rho,\vartheta) = \pa_\vartheta p(\vec\varrho,\vartheta) + \frac{1}{\vartheta}D_{\vec\zeta}P(\vec\zeta,\rho,\vartheta)[\vec\zeta]
  = \rho + 4\vartheta^3 + \vec\zeta\cdot\vec w.
\end{equation*}}
The two preceding lemmas only rely on the strict convexity of the free energy $h_\vartheta(\vec\varrho)${,} on the fact that its gradient is a bijection from $\R_+^N$ to $\R^N$, and (for \eqref{2.DPtheta}) on $\Pi(\pa_\vartheta\vec\mu)=0$. For the compactness analysis, we need additional structural properties, in particular precise growth estimates. 

\begin{lemma}[Growth estimates for the derivatives of $P$]
Set $M_*=\min_{i=1,\ldots,N}m_i$ and $M^*=\max_{i=1,\ldots,N}m_i$. Let $P(\vec\zeta,\rho,\vartheta)$ be the function defined in \eqref{2.P} and associated to the pressure \eqref{1.p}. There exists a constant $C>0$, depending only on $(\vec{m},\gamma,N{,c_W})$, such that for all $\rho>0$, $\vartheta>0$, and $\vec\zeta, \vec\eta\in\mathrm{span}\{\vec{1}\}^\perp$,
\begin{align}
  |D_{\vec\zeta}P(\vec\zeta,\rho,\vartheta)[\vec\eta]|
  &\le C\vartheta|\vec\eta|\big(\rho(1+\vartheta)+\rho^\gamma\big), 
  \label{2.estDPzeta} \\
  |\pa_\vartheta P(\vec\zeta,\rho,\vartheta)|
  &\le \frac{C}{\vartheta}\big(\vartheta^4 + \rho^\gamma
  + \rho(\vartheta+1)(|\ln\rho|+|\ln\vartheta|+1)\big),
  \label{2.estDPtheta} \\
  \max\{\vartheta, 1/(M^*N)\} \le \pa_\rho P(\vec\zeta,\rho,\vartheta)
  &\le \vartheta + \frac{\gamma\rho^{\gamma-1}}{M_*^\gamma}
  + \frac{1}{M_*}. \label{2.estDPrho}
\end{align}
{Moreover, $|\pa_\vartheta P(\vec\zeta,\rho,\vartheta)|\le \rho+4\vartheta^3 + C|\vec\zeta|\big(\rho(1+\vartheta)+\rho^\gamma\big)$.}
\end{lemma}

\begin{proof}
We use the representation formulas of Lemma \ref{lem.press}. For this, we first estimate the expression $\vec{1}^T \HH_\vartheta(\vec\varrho)^{-1}\vec{1}$, recalling that $\HH_\vartheta(\vec\varrho):= (H_{ij})_{i,j=1}^N$ is the Hessian of the free energy $h_\vartheta(\vec\varrho)=\rho\psi(\vec\varrho,\vartheta)$.
Taking into account definition \eqref{1.psi} of the free energy, a calculation yields
\begin{align*}
  H_{ij} = \frac{\gamma n_{\rm tot}^{\gamma-2}}{m_im_j}
  + \frac{\vartheta}{\rho} + \frac{\delta_{ij}}{m_i\varrho_i}
  \quad\mbox{for }i,j=1,\ldots,N.
\end{align*}
In the following, we estimate $\vec{1}^T\mathbb{H}_\vartheta^{-1}\vec{1}$ and $\mathbb{H}_\vartheta^{-1}\vec{1}$.

It follows from the previous formulas that, for $\vec{\xi}\in\R^N$,
\begin{align}\label{2.xiHxi}
  \vec{\xi}^{\, T}\mathbb{H}_\vartheta\vec\xi 
  = \gamma n_{\rm tot}^{\gamma-2}\bigg(\sum_{i=1}^N\frac{\xi_i}{m_i}
  \bigg)^2 + \frac{\vartheta}{\rho}\bigg(\sum_{i=1}^N\xi_i\bigg)^2
  + \sum_{i=1}^N\frac{\xi_i^2}{m_i\varrho_i},
\end{align}
and consequently, using $\sum_{i=1}^N\xi_i^2 \ge N^{-1}(\sum_{i=1}^N\xi_i)^2$ and $\varrho_i\le\rho$,
\begin{align}\label{2.1H1le}
  \vec{1}^{\, T}\mathbb{H}_\vartheta^{-1}\vec{1}
  &= \sup_{\vec\xi\neq 0}\frac{(\vec\xi\cdot\vec{1})^2}{
  \vec{\xi}^T\mathbb{H}_\vartheta\vec\xi}
  \le \sup_{\vec\xi\neq 0}\frac{(\sum_{i=1}^N\xi_i)^2}{
  (\vartheta/\rho)(\sum_{i=1}^N\xi_i)^2 
  + \sum_{i=1}^N\xi_i^2/(m_i\varrho_i)} \\
  &\le \frac{1}{\vartheta/\rho + 1/(M^*N\rho)}
  \le \frac{\rho}{\vartheta}\min\{1,M^*N\vartheta\}. \nonumber 
\end{align}
Choosing $\vec\xi=\vec\varrho$, we can derive the lower bound
\begin{align}\label{2.1H1ge}
  \vec{1}^T\mathbb{H}_\vartheta^{-1}\vec{1}
  &\ge \frac{(\sum_{i=1}^N\varrho_i)^2}{
  (\vartheta/\rho)(\sum_{i=1}^N\varrho_i)^2 
  + \gamma n_{\rm tot}^{\gamma-2}(\sum_{i=1}^N\varrho_i/m_i)^2
  + \sum_{i=1}^N\varrho_i^2/(m_i\varrho_i)} \\
  &= \frac{\rho^2}{\vartheta\rho 
  + \gamma n_{\rm tot}^\gamma + n_{\rm tot}}
  \ge \frac{\rho}{\vartheta + \gamma\rho^{\gamma-1}/M_*^\gamma
  + 1/M_*}. \nonumber 
\end{align}

Next, we estimate $\mathbb{H}_\vartheta^{-1}\vec{1}$. Set $\vec\xi = \mathbb{H}_\vartheta^{-1}\vec{1}$. Then $\mathbb{H}_\vartheta\vec\xi = \vec{1}$ implies that
\begin{align*}
  \vec{\xi}^T\mathbb{H}_\vartheta\vec\xi
  = \sum_{i=1}^N\xi_i \le \frac12\sum_{i=1}^N
  \bigg(\frac{\xi_i^2}{m_i\varrho_i} + m_i\varrho_i\bigg).
\end{align*}
We deduce from \eqref{2.xiHxi} that
\begin{align*}
  \frac{\vartheta}{\rho}\bigg(\sum_{i=1}^N\xi_i\bigg)^2
  + \gamma n_{\rm tot}^{\gamma-2}
  \bigg(\sum_{i=1}^N\frac{\xi_i}{m_i}\bigg)^2
  + \frac12\sum_{i=1}^N\frac{\xi_i^2}{m_i\varrho_i}
  \le \frac12\sum_{i=1}^N m_i\varrho_i
\end{align*}
and therefore 
\begin{align}\label{2.H1}
  |\mathbb{H}_\vartheta^{-1}\vec{1}|^2 = |\vec{\xi}|^2 \leq C(N) \bigg(\sum_{i=1}^N |\xi_i|\bigg)^2 \leq C \sum_{i=1}^N \frac{\xi^2_i}{m_i \varrho_i} \sum_{i=1}^N m_i \varrho_i \leq C(N, \vec{m})\rho^2.
\end{align}

We continue by proving estimates \eqref{2.estDPzeta}--\eqref{2.estDPrho}. Bound \eqref{2.estDPrho} follows immediately from \eqref{2.DPrho}, \eqref{2.1H1le} and \eqref{2.1H1ge}. Next, we estimate the derivative $D_{\vec\zeta}P$. It follows from representation \eqref{2.DPzeta} that
\begin{align*}
  |D_{\vec\zeta}P(\vec\zeta,\rho,\vartheta)[\vec\eta]|
  = \bigg|\vartheta\vec\eta\cdot\bigg(
  \vec\varrho - \rho\frac{\mathbb{H}_\vartheta^{-1}\vec{1}}{
  \vec{1}^T\mathbb{H}_\vartheta^{-1}\vec{1}}\bigg)\bigg|
  \le \vartheta\rho|\vec\eta|
  \bigg(1 + \frac{|\mathbb{H}_\vartheta^{-1}\vec{1}|}{
  |\vec{1}^T\mathbb{H}_\vartheta^{-1}\vec{1}|}\bigg).
\end{align*}
Applying \eqref{2.1H1ge} and \eqref{2.H1}, we arrive at \eqref{2.estDPzeta}.  It remains to estimate $\pa_\vartheta P$. We find from representation \eqref{2.DPtheta}, definition \eqref{1.mu} of $\vec\mu$, and definition \eqref{1.p} of $p$ that 
\begin{align}\label{2.dP}
  |\pa_\vartheta P(\vec\zeta,\rho,\vartheta)|
  &= \bigg|\pa_\vartheta p(\vec{\varrho},\vartheta) + \frac{\vec\mu}{\vartheta}
  \cdot\bigg(\vec\varrho - \rho
  \frac{\mathbb{H}_\vartheta^{-1}\vec{1}}{\vec{1}^T\mathbb{H}_\vartheta^{-1}\vec{1}}
  \bigg)\bigg| \\
  &= \frac{1}{\vartheta}\bigg|\vartheta(\rho+4\vartheta^3)
  + \frac{\gamma}{\gamma-1}n_{\rm tot}^{\gamma}
  -c_W\rho\vartheta\ln\vartheta + \rho\vartheta(\ln\rho+1) \nonumber \\
  &\phantom{xx}+ \sum_{i=1}^N n_i(\ln n_i+1)
  - \rho\frac{\vec\mu^T\mathbb{H}_\vartheta^{-1}\vec{1}}{
  \vec{1}^T\mathbb{H}_\vartheta^{-1}\vec{1}}\bigg|. \nonumber 
\end{align}
Since $\mathbb{H}_\vartheta$ is symmetric and positive definite, the Cauchy--Schwarz inequality yields
\begin{align*}
  \frac{\vec{\mu}^T\mathbb{H}_\vartheta^{-1}\vec{1}}{
  \vec{1}^T\mathbb{H}_\vartheta^{-1}\vec{1}}
  \le \sqrt{\frac{\vec{\mu}^T\mathbb{H}_\vartheta^{-1}\vec{\mu}}{
  \vec{1}^T\mathbb{H}_\vartheta^{-1}\vec{1}}}
  \sqrt{\frac{\vec{1}^T\mathbb{H}_\vartheta^{-1}\vec{1}}{
  \vec{1}^T\mathbb{H}_\vartheta^{-1}\vec{1}}}
  = \sqrt{\frac{\vec{\mu}^T\mathbb{H}_\vartheta^{-1}\vec{\mu}}{
  \vec{1}^T\mathbb{H}_\vartheta^{-1}\vec{1}}}.
\end{align*}
The numerator of the previous expression can be formulated as
\begin{align*}
  \vec{\mu}^T\mathbb{H}_\vartheta^{-1}\vec{\mu}
  = \sup_{\vec\xi\neq 0}\frac{(\vec\xi\cdot\vec\mu)^2}{
  \vec{\xi}^T\mathbb{H}_\vartheta\vec\xi}.
\end{align*}
We infer from \eqref{1.mu} and \eqref{2.xiHxi} that
\begin{align*}
  (\vec\xi\cdot\vec\mu)^2 &= \bigg(\frac{\gamma}{\gamma-1}
  n_{\rm tot}^{\gamma-1}\sum_{i=1}^N\frac{\xi_i}{m_i}
  + \big(\vartheta(\ln\rho+1) - c_W\vartheta\ln\vartheta\big)
  \sum_{i=1}^N\xi_i
  + \sum_{i=1}^N(\ln n_i+1)\frac{\xi_i}{m_i}\bigg)^2 \\
  &\le 3\bigg\{\frac{\gamma^2}{(\gamma-1)^2}n_{\rm tot}^{2\gamma-2}
  \bigg(\sum_{i=1}^N\frac{\xi_i}{m_i}\bigg)^2 
  + \vartheta^2\big(\ln\rho + 1 - c_W\ln\vartheta\big)^2
  \bigg(\sum_{i=1}^N\xi_i\bigg)^2 \\
  &\phantom{xx}
  + \bigg(\sum_{i=1}^N(\ln n_i+1)\frac{\xi_i}{m_i}\bigg)^2\bigg\}, \\
  \vec{\xi}^T\mathbb{H}_\vartheta\vec\xi
  &= \gamma n_{\rm tot}^{\gamma-2}\bigg(\sum_{i=1}^N\frac{\xi_i}{m_i}
  \bigg)^2 + \frac{\vartheta}{\rho}\bigg(\sum_{i=1}^{N}\xi_i\bigg)^2
  + \sum_{i=1}^N\frac{\xi_i^2}{m_i\varrho_i}.
\end{align*}
Inserting all these estimates into \eqref{2.dP} and using \eqref{2.1H1ge} we verify after lengthy but straightforward computations that \eqref{2.estDPtheta} holds.
\end{proof}

\section{Weak compactness of solutions}\label{sec.comp}

There are two main issues in the proof of weak compactness of solutions: the strong convergence of the temperature and the strong convergence of all densities. The former will be based on a rather standard approach from the theory of the compressible Navier--Stokes--Fourier system. The latter will be solved in two steps. First, based on the estimates from the previous section, the effective viscous flux identity, and the renormalization of the continuity equation for the total density, we show the strong convergence of the total density. Then, based on compactness properties of the projection of the chemical potentials, we show strong convergence of all other quantities, in particular of the partial densities.

\subsection{Energy, entropy and pressure estimates}

We consider a sequence of sufficiently regular solutions $(\vec{\varrho}_n, \bm{v}_n, \vartheta_n)$, $n\in \N$, satisfying our weak formulation from Definition \ref{weak_solution}. We denote $\rho_n = \sum_{i=1}^N \varrho_{n,i}$.
Recall that the energy inequality \eqref{energy_inequality_1} together with the entropy inequality \eqref{entropy_ineq_weak} with $\phi\equiv 1$ yield the following estimates 

\begin{equation}\label{estimate_energy_2}
\begin{aligned}
 \sum_{i=1}^N &\|\varrho_{n,i}\|_{L^\infty(0,T;L^\gamma (\Omega))} + \|\vartheta_n\|_{L^\infty(0,T;L^4 (\Omega))}   + \|\rho_n\vartheta_n\|_{L^\infty(0,T;L^1 (\Omega))} \\
 & + \|\sqrt{\rho_n}|\bm{v}_n|\|_{L^\infty(0,T;L^2 (\Omega))} + \alpha \|\vartheta_n\|_{L^1((0,T)\times \partial \Omega)}\leq C(\mbox{data}).
 \end{aligned}
\end{equation}
as well as
\begin{equation} \label{entropy_estimates_2}
\begin{aligned}
\bigg\|\Pi&\bigg(\na \frac{\mu_n}{\vartheta_n}\bigg)
\bigg\|_{L^2(\Omega_T)} 
+ \bigg\|\Pi\bigg( \frac{\mu_n}{\vartheta_n}\bigg)
\bigg\|_{L^q(\Omega_T)} 
+ \|\nabla \ln \vartheta_n\|_{L^2(\Omega_T)}  \\ 
&+ {\alpha}\bigg\|\frac{1}{\vartheta_n}\bigg\|_{L^1((0,T)\times \partial \Omega)}
 + \|\nabla \vartheta_n^{m/2}\|_{L^2(\Omega_T)} 
+ \|\bm{v}_n\|_{L^2(0,T;W^{1,2}(\Omega))}  \leq C(\mbox{data}),
\end{aligned}
\end{equation}
with some $q>2$, recalling that $\Omega_T=(0,T)\times\Omega$. Note that $\vec{\mu}_n = \vec{\mu}(\vec{\varrho}_n,\vartheta_n)$. {The bound for $\na\ln\vartheta_n$ in $L^2(\Omega_T)$ follows from the computations after \eqref{2.ei}. A Poincar\'e-type inequality then implies a bound for $\ln\vartheta_n$ in $L^2(0,T;H^1(\Omega))$.} Combining these mentioned estimates, we obtain
\begin{equation} \label{est_temp_2}
\|\vartheta_n\|_{L^r(0,T;L^q(\Omega))} \leq C,
\end{equation}
where $(3m-4)/r + 12/q =3$, $q\in [4,3m]$, $r \geq m$ (if $m >\frac 43$).
Finally, it follows after an application of the Bogovskii operator that
\begin{equation}\label{density_2}
\|\rho_n\|_{L^{\gamma +\Theta}(\Omega_T)}\leq C(\mbox{data}) \quad\mbox{for } \Theta \leq \min\bigg\{\frac 14 \gamma, \frac 23 \gamma -1\bigg\}, \ \gamma > \frac 32.
\end{equation}
To obtain an improved estimate for $\gamma>12/5$, we may rely on refined temperature estimates for sufficiently large values of $m$.

\subsection{Strong convergence of the temperature}

We follow the procedure of \cite{FeNo17}. Let $(\rho_n, \vec{\varrho}_n,$ $\bm{v}_n, \vartheta_n)$ be a sequence of weak solutions to our problem, setting $\rho_n = \sum_{i=1}^N (\varrho_{n,i}$. Let us denote by $(\rho,\vec{\varrho},\bm{v},\vartheta)$ the corresponding weak limits in the spaces determined by the estimates stated above. 

In this subsection, we aim to show that $\vartheta_n$ converges in fact strongly to $\vartheta$ in $L^p(\Omega_T)$ for some $p>1$. 
We proceed as follows. By the div-curl lemma, we show that
\begin{equation} \label{Div_Curl}
  \overline{\rho s(\rho,\vartheta) T_k(\vartheta)} =   \overline{\rho s(\rho,\vartheta)} \ \overline{ T_k(\vartheta)},
\end{equation}
where the bar denotes the weak limit and $T_k(z)$ is the standard cut-off function (identity for $z\leq k$, then concave, equal to a constant (e.g., $2k$) for $z>3k${)}.

We consider each term in the entropy separately and show that 
\begin{equation*} 
\overline{\vartheta^3 T_k(\vartheta)} = \overline{\vartheta^3} \ \overline{T_k(\vartheta)}.
\end{equation*}
Thus, passing to the limit $k\to \infty$,
$$
\overline{\vartheta^4} = \overline{\vartheta^3}\vartheta,
$$
which implies the strong convergence of the temperature. {Indeed, we conclude from  $\int_0^T\int_{\Omega}(\vartheta_n^3-\vartheta^3)(\vartheta_n-\vartheta)\varphi\dx\dt\to\int_0^T\int_{\Omega}(\overline{\vartheta^4}-\overline{\vartheta^3}\vartheta)\varphi\dx\dt=0$ for $\varphi\ge 0$ and $(a^3-b^3)(a-b)\ge |a-b|^4$ that 
\begin{align*}
  \int_0^T\int_\Omega |\vartheta_n-\vartheta|^4\dx\dt
  \le \int_0^T\int_\Omega(\vartheta_n^3-\vartheta^3)
  (\vartheta_n-\vartheta)\dx\dt\to 0.
\end{align*}}

Let us start with \eqref{Div_Curl}. First note that (no extra assumption is needed except for $\gamma >3/2$)
$\rho_n s(\rho_n,\vartheta_n) = -\rho_n \ln \rho_n + 4\vartheta_n^3 + c_W\rho_n (\ln\vartheta_n +1)$ is bounded in some $L^p(\Omega_T)$, $p>1$, and thus all the weak limits are well defined.

Note also that the entropy fluxes are bounded in $L^p(\Omega_T)$ for some $p>1$. {This is needed for the application of the div-curl lemma below (and also for the limit passage later).} Therefore, we require the lower bound on the source term $r_i$ with a power larger than $2$ and we also need $M_i \leq C \vartheta$ for $\vartheta$ small. The rest is straightforward.

Concerning the entropy production, we need that it is bounded at least in $L^1(\Omega_T)$ {(in the space of measures, since we have an inequality)}, which is precisely the case. As $L^1(\Omega_T)$ {(and the space of bounded measures)} is compactly embedded in $W^{-1,s}(\Omega_T)$ for $1\le s<4/3$, we can apply the four{-}dimensional version of the div-curl lemma, as
$$
\pa_t (\rho_n s(\rho_n,\vartheta_n)) + \Div (\text{entropy fluxes}) = \text{production terms}
$$
and
for $\bm{W}_n= (T_k(\vartheta_n),0,0,0)$ we have
$$
\operatorname{curl}_{t,x} T_k(\vartheta_n) = T_k'(\vartheta_n) \left(
\begin{array} {cc}
{\mathbf 0}, & \nabla \vartheta_n \\
{-}\nabla^T \vartheta_n, & {\mathbf 0}
\end{array} \right)
$$
{which is bounded in $L^2(\Omega_T)$, since $T_k'(\vartheta_n)\na\vartheta_n = T_k'(\vartheta_n)\vartheta_n\na\ln\vartheta_n$ and $\vartheta_n\le 3k$ on the support of $T_k'(\vartheta_n)$,} and we can directly apply the div-curl lemma to conclude \eqref{Div_Curl}. Note that the integrability of the entropy fluxes leads to the restrictions ${\beta_4} < \gamma/3$ and ${\beta_5} < 4/3$.

Next we consider the terms in the entropy. Since both $\vartheta \mapsto \vartheta^3$ and $\vartheta \mapsto T_k(\vartheta)$ are increasing functions, we have
$$
\overline{\vartheta^3 T_k(\vartheta)} \geq \overline{\vartheta^3}\ \overline{T_k(\vartheta)}.
$$
We therefore need to show that
$$
\overline{(-\rho \ln \rho + c_W \rho (\ln \vartheta +1))T_k(\vartheta)} \geq \overline{-\rho \ln \rho + c_W \rho (\ln \vartheta +1)}\ \overline{T_k(\vartheta)}{{}-e_k},
$$
{where $\|e_k\|_{L^1(\Omega_T)}\to 0$ as $k\to\infty$}.
The first term is very easy: We may apply directly \cite[Theorem 11.37]{FeNo17}, {using condition $\gamma>3/2$}. We conclude that 
$$
\overline{-\rho \ln \rho T_k(\vartheta)} = \overline{-\rho \ln \rho} \ \overline{T_k(\vartheta)}.
$$
It remains to deal with the last term. We want to show that
$$
\overline{ \rho \ln \vartheta T_k(\vartheta)} \geq \overline{ \rho \ln \vartheta}\, \overline{T_k(\vartheta)}.
$$
The other term can be again treated as above. We clearly have
\begin{align*}
\sup_n \big\|\rho_n \ln \vartheta_n T_k (\vartheta_n)-\rho_n \ln (T_k(\vartheta_n)) T_k (\vartheta_n)\big\|_{L^1(\Omega_T)} &\to 0, \\
\sup_n \big\|\rho_n \ln \vartheta_n \overline{T_k (\vartheta)}-\rho_n \ln (T_k(\vartheta_n)) \overline{T_k (\vartheta)}\big\|_{L^1(\Omega_T)} \to 0
\end{align*}
as $k \to \infty$. We need to verify that
$$
\overline{\rho \ln(T_k(\vartheta)) T_k(\vartheta)} \geq \overline{\rho \ln(T_k(\vartheta))} \ \overline{T_k(\vartheta)}.
$$
As $\vartheta \mapsto \ln (T_k(\vartheta))$ is monotone, we have in fact
$$
\big(\rho_n \ln (T_k(\vartheta_n)) - \rho_n \ln (\overline{T_k(\vartheta)})\big) (T_k(\vartheta_n) - \overline{T_k(\vartheta)}) \geq 0.
$$
Thus, it is enough to verify that
$$
\lim_{n\to \infty} \int_0^T \int_\Omega \rho_n \ln (\overline{T_k(\vartheta)}) (T_k(\vartheta_n) - \overline{T_k(\vartheta)}) \dx\dt =0.
$$
{It follows from $\overline{\ln T_k(\vartheta)} \le\ln\overline{T_k(\vartheta)} \le\ln(2k)$ by the concavity of $\ln$ and the boundednes of $\ln T_k(\vartheta_n)$ in $L^2(0,T;W^{1,2}(\Omega))$ that $\ln (\overline{T_k(\vartheta)}) \in L^2(0,T; L^6(\Omega))$.} Hence, for any $\varepsilon >0$, there exists  $z_\varepsilon \in C^1([0,T]\times \overline{\Omega})$ such that
$$
\|\ln (\overline{T_k(\vartheta)}) - z_\varepsilon\|_{L^2(0,T; L^6(\Omega))} < \varepsilon.
$$
Fix $\varepsilon >0$. Then, since $\rho_n$ is bounded in $L^\infty(0,T;L^{3/2}(\Omega))$,
$$
\|\rho_n (\ln (\overline{T_k(\vartheta)}) - {z_\varepsilon})\|_{L^2(0, T; L^{6/5}(\Omega))} \leq C\varepsilon.
$$
{For the smooth function $z_\varepsilon$, we have $\lim_{n\to\infty}\int_0^T\int_\Omega \rho_n z_\varepsilon(T_k(\vartheta_n)-\overline{T_k(\vartheta)})\dx\dt=0$} by {\cite[Theorem 11.37]{FeNo17} (this time with $p=1$), and since $\varepsilon>0$ is arbitrary, we conclude.}

\subsection{Strong convergence of the total density}\label{sec.convdens}

Before dealing with the strong convergence of the total density, let us have a look at the limit passages of the weak formulation of our problem. Recall that, at this moment, the only quantity that converges strongly in some $L^p$-space is the temperature. 

We pass to the limit in the balance of partial masses:
\begin{equation} \label{partial_masses_weak_limit}
\int_0^T\int_\Omega  \big(\varrho_i \pa_t \phi + (\varrho_i \bm{v} + \overline{\bm{J}_i})\cdot \nabla \phi \big) \dx\dt  + \int_0^T \int_\Omega \overline{r_i} \phi \dx\dt + \int_\Omega \varrho_{i}^0 \phi(0,\cdot)\dx = 0
\end{equation}
for all $\phi \in C^\infty_0([0,T)\times \overline{\Omega})$, $i=1,2,\dots, N$. The bars here and below denote again the weak limits of the corresponding sequences. We also tacitly assumed that the initial datum is independent of $n$ or compact. Recall that the convergence of the (nonlinear) convective term follows exactly as in the case of the Navier--Stokes equations and is based on the compactness of the sequence of densities in the time variable and compactness of the velocity in the spatial variables. Note also that passing to the limit requires the conditions {$\beta_1<q$, $\beta_2<m+8/3$, and $\beta_3 <\gamma + \min\{2\gamma/3-1,\gamma/4\}$, where we used that $m>4/3$ (so that, by \eqref{est_temp_2}, $\vartheta_n$ is bounded in $L^{m+8/3}(\Omega_T)$)}. Summing up the equations{,} the problem reduces to the continuity equation for the total density
\begin{equation*} 
\int_0^T \int_\Omega \big (\rho\pa_t \phi  + \rho \bm{v}\cdot \nabla \phi \big)\dx\dt + \int_\Omega \rho^0 \phi(0,\cdot)\dx =0
\end{equation*}
for all $\phi \in C^\infty_0([0,T)\times \overline{\Omega})$. 

For the momentum equation, we have
\begin{equation} \label{lin_mom_weak_limit}
\begin{aligned}
&\int_0^T \int_\Omega \bigg[\rho \bm{v} \cdot \pa_t\bm{\varphi} + \rho (\bm{v}\otimes\bm{v}):\nabla \bm{\varphi} -2\lambda_1(\vartheta) \bigg(\frac 12 (\nabla \bm{v} + \nabla^T\bm{v}) - \frac 13 \Div\bm{v} \mathbb{I}\bigg):\nabla \bm{\varphi} \bigg]\dx\dt \\
& + \int_0^T \int_\Omega \big( - \lambda_2(\vartheta) \Div \bm{v} \Div\bm{\varphi} + \overline{p(\vec{\varrho},\vartheta)} \Div \bm{\varphi} + \rho \bm{b}\cdot \bm{\varphi} \big) \dx\dt + \int_\Omega \rho^0 \bm{v}^0 \cdot \bm{\varphi}(0,\cdot)\dx = 0
\end{aligned}
\end{equation}
for all $\bm{\varphi} \in C^\infty_0 ([0,T)\times \Omega)$ if we consider the Dirichlet boundary condition ($\bm{v} = \bm{0}$ on $\partial \Omega$), or $\bm{\varphi} \in C^\infty ([0,T]\times \overline{\Omega})$ with $\bm{\varphi}(T,\cdot) = \bm{0}$ and $\bm{\varphi}(t,x)\cdot \bm{\nu}(x) =0$ for $x\in \partial \Omega$ if we consider the total slip (Navier) boundary condition for the velocity. Note that the weak convergence of the convective term is based on a similar argument as in the partial masses balances: The linear momentum $\rho_n \bm{v}_n$ is compact in the time variable and the velocity in the space variables.

The limit entropy inequality has the form
\begin{align*}
 & \int_0^T \int_\Omega  \bigg(-\sum_{i=1}^N \bm{J}_i \cdot \nabla \bigg(\frac{\mu_i}{\vartheta}\bigg) + \bm{Q} \cdot \nabla \bigg(\frac 1\vartheta\bigg) - \sum_{i=1}^N r_i \frac{\mu_i}{\vartheta}  + \frac{\mathbb{S}:\nabla \bm{v}}{\vartheta}\bigg) \phi \dx\dt  \\
 &+ \alpha \int_0^T \int_{\partial \Omega} \frac{\vartheta_0}{\vartheta}\phi \dd S \dt \leq  -\int_0^T\int_\Omega \bigg[\overline{\rho s} \partial_t \phi +\bigg(\overline{\rho \bm{v} s} {{}- \sum_{i=1}^N \overline{\frac{\mu_i}{\vartheta} \bm{J}_i} +\overline{\frac{1}{\vartheta}\bm{Q}}}\bigg)\cdot \nabla \phi\bigg]\dx\dt \\
 & +\alpha \int_0^T \int_{\partial \Omega} \phi \dd S \dt -\int_\Omega \rho^0 s^0 \phi(0,\cdot)\dx
\end{align*}
for all $\phi \in C^\infty_0([0,T)\times \overline{\Omega})$, $\phi \geq 0$. Finally, the energy inequality becomes
\begin{equation} \label{energy_inequality_limit}
\begin{aligned}
&\int_\Omega \bigg( \frac{1}{\gamma-1}n_{\rm tot}^\gamma + 3 \vartheta^4 + c_W \rho \vartheta + \frac 12 \rho|\bm{v}|^2 + \sum_{i=1}^N n_i \ln n_i\bigg)(t,\cdot)\dx + \alpha \int_0^t \int_{\partial \Omega} \vartheta \,{\rm d}S \,{\rm d}\tau \\
&\leq \int_0^t\int_\Omega  \rho \bm{b}\cdot \bm{v} \dx\,{\rm d}\tau + \int_\Omega \rho^0 E^0\dx + \alpha \int_0^t \int_{\partial \Omega} \vartheta_0  {\rm d}S \,{\rm d}\tau,
\end{aligned}
\end{equation} 
where $E^0 = e^0 + \frac 12 |\bm{v}^0|^2$. Note that on the left-hand side of both the entropy and energy inequalities, we used the weak lower semicontinuity of several terms.

We are now ready to deal with the strong convergence of the total density.
The starting point of the analysis is the following result
\begin{lemma} \label{pressure-sign}
The following holds for any $k\in \mathbb{N}$
\begin{equation}\label{preesur-key}
\overline{p(\vec{\varrho},\vartheta) T_k(\rho)} \ge \overline{p(\vec{\varrho},\vartheta)} \; \overline{T_k(\rho)}.
\end{equation}
\end{lemma}

\begin{proof}
Let $(\rho_n, \vec{\varrho}_n, \bm{v}_n, \vartheta_n)$ be a sequence of weak solutions satisfying the available estimates.

\emph{Step 1: Weak convergences}.
We conclude from the a priori estimates that, up to a subsequence,
\begin{align*}
p(\vec{\varrho}_n,\vartheta_n) \rightharpoonup \overline{p}
& \quad\text{weakly in } L^1(\Omega_T), \\
T_k(\rho_n) \rightharpoonup^* \overline{T_k(\rho)}
& \quad\text{weakly$^*$ in } L^\infty(\Omega_T).
\end{align*}

\emph{Step 2: Change of variables}.
Set
\[
\vec{\zeta}_n := \Pi\!\left(\frac{\vec{\mu}_n}{\vartheta_n}\right).
\]
It follows from Lemma~\ref{lem.press} that $p(\vec{\varrho}_n,\vartheta_n) = P(\vec{\zeta}_n,\rho_n,\vartheta_n)$. {We extend $P$ continuously to $\rho=0$ by setting $P(\vec\zeta,0,\vartheta) = \vartheta^4$.}

\emph{Step 3: Auxiliary convergence via the div-curl lemma}.
Let $\tilde{\rho} \ge 0$ be a smooth bounded function and $\ell\in\N$. We claim that
\begin{equation}\label{pn2}
P(\vec{\zeta}_n,\tilde{\rho},T_\ell(\vartheta_n))\, T_k(\rho_n)
\rightharpoonup
\overline{P(\vec{\zeta},\tilde{\rho},T_\ell(\vartheta))}\ 
\overline{T_k(\rho)}
\quad \text{weakly in } L^1(\Omega_T).
\end{equation}
To prove this statement, we set
\[
\bm{P}_n := (P(\vec{\zeta}_n,\tilde{\rho},T_l(\vartheta_n)),0,0,0),
\quad
\bm{R}_n := (T_k(\rho_n), T_k(\rho_n)\bm{v}_n).
\]
Using the growth estimates \eqref{2.estDPzeta}--\eqref{2.estDPrho},
together with \eqref{entropy_estimates_2}, we obtain
\[
\|\operatorname{curl}_{t,x}\,\bm{P}_n\|_{L^1(\Omega_T)} \le C{(\ell,\tilde\rho)}.
\]
{Note that $\operatorname{curl}_{t,x}\bm{P}_n$ only involves the spatial gradient $\na_x P(\vec\zeta_n,\tilde\rho,T_l(\vartheta_n)) = D_{\vec\zeta}P[\na\vec\zeta_n] + \pa_\rho P\,\na\tilde\rho + \pa_\vartheta P\,T_l'(\vartheta_n)\na\vartheta_n$, and that $\bm{P}_n$ is bounded in $L^\infty(\Omega_T)$, since $0\le n_{\rm tot}\le\tilde\rho/M_*$ and $T_\ell(\vartheta_n)\le 2\ell$.}
The pair $(\rho_n,\bm{v}_n)$ satisfies the renormalized continuity equation (provided $\gamma \geq 9/5$)
\begin{equation*}
\partial_t B(\rho_n) + \Div (B(\rho_n)\bm{v}_n)
+ \big(B'(\rho_n)\rho_n - B(\rho_n)\big)\Div \bm{v}_n = 0
\end{equation*}
for any bounded $\mathcal{C}^1$ function $B$ with $B'(z)z$ bounded. Choosing $B = T_k$, we deduce that $\bm{R}_n$ satisfies
\[
\|\Div_{t,x}\,\bm{R}_n\|_{L^1(\Omega_T)} \le C.
\]
Since $\bm{P}_n$ is bounded in $L^\infty(\Omega_T)$ and $\bm{R}_n$ in $L^2(\Omega_T)$, we can apply the div-curl lemma to conclude \eqref{pn2}.

\emph{Step 4: Monotonicity argument}. Let $\varphi \ge 0$. Then
\[
\begin{aligned}
\int_0^T\int_{\Omega}& \big(\overline{p(\vec{\varrho},\vartheta) T_k(\rho)} 
- \overline{p(\vec{\varrho},\vartheta)}\, \overline{T_k(\rho)}\big)\varphi \dx \dt \\
&=
\lim_{n\to\infty} \int_0^T\int_{\Omega} 
P(\vec{\zeta}_n,\rho_n,\vartheta_n)
(T_k(\rho_n)-\overline{T_k(\rho)}) \varphi \dx\dt.
\end{aligned}
\]
Set $b_k:=\overline{T_k(\rho)}$.
Since $T_k$ is continuous and nondecreasing,
with $T_k(0)=0$ and $T_k(3k)=2k$, we can
define a bounded nondecreasing function
$f_k:[0,2k]\to[0,3k]$ such that
\[
T_k(f_k(s))=s
\qquad\text{for all }s\in[0,2k].
\]
For instance, we may take $f_k(s):=\min\{r\in[0,3k]:T_k(r)=s\}$.
Setting $r_k:=f_k(b_k)$, we have
\[
0\le r_k\le 3k,
\qquad T_k(r_k)=b_k.
\]
By the monotonicity of $P$ with respect
to its second argument and the
monotonicity of $T_k$, we obtain
\[
\begin{aligned}
&\big(P(\vec{\zeta}_n,\rho_n,\vartheta_n)
-P(\vec{\zeta}_n,r_k,\vartheta_n)\big)
\big(T_k(\rho_n)-b_k\big)\ge 0.
\end{aligned}
\]
Hence,
\begin{equation} \label{63a}
\begin{aligned}
\lim_{n\to\infty}\int_0^T\int_{\Omega}
&P(\vec{\zeta}_n,\rho_n,\vartheta_n)
(T_k(\rho_n)-\overline{T_k(\rho)}) \varphi \dx\dt \\
&\ge
{\limsup_{n\to\infty}}
\int_0^T\int_{\Omega} P(\vec{\zeta}_n,r_k,\vartheta_n)
(T_k(\rho_n)-\overline{T_k(\rho)}) \varphi \dx\dt.
\end{aligned}
\end{equation}

\emph{Step 5: Identification of the limit}.
Since {$0\le r_k\le 3k$ and $0\le n_{\rm tot}\le\rho/M_*$, we have}
\[
{|P(\vec{\zeta}_n,r_k,\vartheta_n)|
\le C(k)(1+\vartheta_n^4),}
\]
{and by \eqref{est_temp_2} (recall that $m>4/3$, so that $4<m+8/3$),} the sequence is bounded in $L^{1+\delta}(\Omega_T)$ for some $\delta>0$. Let $\tilde{\rho}_l \in C^\infty(\overline{\Omega_T})$, $0\le\tilde\rho_l\le 3k+1$, such that $\tilde{\rho}_l \to r_k$ a.e.\ in $\Omega_T$. Then, for any $\varepsilon>0$, there exists $\ell$ such that
\[
{\sup_{n\in\N}}\int_0^T\int_\Omega  |P(\vec{\zeta}_n,\tilde{\rho}_\ell,T_\ell(\vartheta_n))
-
P(\vec{\zeta}_n,r_k,\vartheta_n)|\dx\dt \le \varepsilon.
\]
{Indeed, by \eqref{2.estDPrho}, $|P(\vec\zeta_n,\tilde\rho_l,\vartheta_n)-P(\vec\zeta_n,r_k,\vartheta_n)|\le C(k)(1+\vartheta_n)|\tilde\rho_l-r_k|$, which is small in $L^1(\Omega_T)$ uniformly in $n$. Moreover, $|P(\vec\zeta_n,\tilde\rho_l,T_l(\vartheta_n))-P(\vec\zeta_n,\tilde\rho_l,\vartheta_n)|\le C(k)(1+\vartheta_n^4)1_{\{\vartheta_n>l\}}$, which is small uniformly in $n$ by the equi-integrability of $\vartheta_n^4$.}
Using \eqref{pn2}, we find that 
\[
\overline{P(\vec{\zeta},\tilde{\rho}_l,T_l(\vartheta)) T_k(\rho)}
=
\overline{P(\vec{\zeta},\tilde{\rho}_l,T_l(\vartheta))}
\,\overline{T_k(\rho)}.
\]
We pass to the limit $\ell\to\infty$ to conclude that 
\[
\overline{P(\vec{\zeta},r_k,\vartheta) T_k(\rho)}
=
\overline{P(\vec{\zeta},r_k,\vartheta)}
\,\overline{T_k(\rho)}.
\]
Applying this identity in \eqref{63a}, we obtain \eqref{preesur-key}.
\end{proof}

The next step is to show the identity known under the name {\it effective viscous flux identity}, which reflects the fact that a combination of certain quantities in the momentum equation has better compactness properties than the terms separately.

The proof is almost identical to the proof of this identity in the case of the compressible Navier--Stokes--Fourier equations, and we therefore only comment on the main steps. For the sequence of weak formulations, we use in the momentum equation the test function $g(t,x)\nabla \Delta^{-1}(1_\Omega T_k (\rho_n))$, where the cut-off function $T_k$ has been introduced above and $g$ is a compactly supported function in $\Omega_T$. Similarly, for the limit equation \eqref{lin_mom_weak_limit}, we use the test function $g(t,x)\nabla \Delta^{-1}(1_\Omega \overline{T_k (\rho)})$. Employing the renormalized formulation of the continuity equation as well as the limit of the renormalized solution, the div-curl lemma, the strong convergence of the temperature, and another commutator lemma to deal with the temperature-dependent viscosities, we end up with the identity
\begin{align*} 
\bigg(\frac 43&\lambda_1(\vartheta) + \lambda_2(\vartheta)\bigg)\overline{\Div \bm{v} T_k(\rho)} - \overline{p(\vec{\varrho},\vartheta) T_k(\rho)} \\
&= 
\bigg(\frac 43\lambda_1(\vartheta) + \lambda_2(\vartheta)\bigg)\Div \bm{v} \overline{T_k(\rho)} - \overline{p(\vec{\varrho},\vartheta)} \, \overline{T_k(\rho)} 
\end{align*}  
a.e. in $\Omega_T$. The details can be found in \cite[Chapter 3]{FeNo17}. 

We deduce from Lemma \ref{pressure-sign} that
\begin{equation*} 
\overline{\Div \bm{v} T_k(\rho)} \geq \Div\bm{v} \,\, \overline{T_k(\rho)}
\end{equation*}
a.e. in $\Omega_T$, {since $(4/3)\lambda_1(\vartheta)+\lambda_2(\vartheta)>0$}.
We next use the renormalized continuity equation. We introduce
$$
L_k(\rho):= \rho \int_1^\rho \frac{T_k(z)}{z^2}\, {\rm d}z
$$
and write (the equations are considered in the weak sense)
\begin{align} \nonumber 
\partial_t L_k (\rho_n) + \Div (L_k(\rho_n)\bm{v}_n) + T_k(\rho_n)\Div \bm{v}_n &= 0, \\
\label{renormalized_nn}
\partial_t L_k (\rho) + \Div (L_k(\rho)\bm{v}) + T_k(\rho)\Div \bm{v} &= 0,
\end{align}
{where \eqref{renormalized_nn} holds by the DiPerna--Lions theory, since $\rho\in L^2(\Omega_T)$ (here $\gamma\ge 9/5$ is used).}
Using as test functions in both equations approximations of $1_{[0,t]}$) and subtracting these equations, we obtain after the limit passage $n\to \infty$:
$$
\begin{aligned}
0\leq \int_\Omega (\overline{L_k(\rho)}-L_k(\rho))(t,\cdot)\dx &= \int_0^t\int_\Omega (T_k(\rho) \Div \bm{v} - \overline{T_k(\rho) \Div \bm{v}})\dx\dd\tau \\
&\leq \int_0^t\int_\Omega (T_k(\rho) \Div \bm{v} - \overline{T_k(\rho)} \Div \bm{v})\dx\dd\tau,
\end{aligned}
$$
{The first inequality follows from the convexity of $L_k$ and the strong convergence of the initial data.
Because of $0\le\rho-\overline{T_k(\rho)}\le\rho\in L^2(\Omega_T)$ and $\overline{T_k(\rho)}\to\rho$ in $L^1(\Omega_T)$, hence in $L^2(\Omega_T)$ by dominated convergence, and similarly $T_k(\rho)\to\rho$ in $L^2(\Omega_T)$), we can pass to the limit $k\to\infty$ leading to} $\overline{\rho \ln \rho} = \rho\ln \rho$ a.e. in $\Omega_T$. This implies, due to the strict convexity of the function $z\mapsto z\ln z$, the a.e.\ convergence as well as strong convergence in $L^q(\Omega_T)$ for any $q<\gamma + \Theta$ of the sequence of total densities.

\begin{remark}\rm 
We cannot show the estimate of the oscillation defect measure unless either all the molar masses are the same or the pressure can be written as $a \rho^\gamma$ plus some term that is monotone in $\rho$. In this situation, we can conclude the strong convergence for any $\gamma > 3/2$.
\end{remark}

\subsection{Weak limit of the system}

To complete the limit passages, we need the following result.

\begin{lemma} \label{lem.conv_partial_densities}
Assume that the sequences $(\vartheta_n, \rho_n)$ converge a.e.\ in $\Omega_T$ to $(\vartheta, \rho)$. Then also $\vec{\varrho}_n$ converge to $\vec{\varrho}$ almost everywhere in $\Omega_T$.
\end{lemma}
\begin{proof}
First, we define 
$$
\vec{\eta}^{\,\varepsilon}_n:=\frac{\Pi(\vec{\mu}_n/\vartheta_n)}{1+\varepsilon |\Pi(\vec{\mu}_n/\vartheta_n)|}.
$$
Then clearly $\vec{\eta}^{\, \varepsilon}_n \rightharpoonup^* \overline{\vec{\eta}^{\,\varepsilon}}$ weakly$^*$ in $L^{\infty}(\Omega_T)$ and also, this time for $\varepsilon \to 0$,
$$
\overline{\vec{\eta}^{\,\varepsilon}} \to \overline{\Pi\left( \frac{\vec{\mu}}{\vartheta}\right)} \quad\textrm{strongly in }L^1(\Omega_T),
$$
{since $\|\vec\eta_n^{\,\varepsilon}-\Pi(\vec\mu_n/\vartheta_n)\|_{L^1(\Omega_T)}\le\varepsilon\|\Pi(\vec\mu_n/\vartheta_n)\|_{L^2(\Omega_T)}^2\le C\varepsilon$,} and thanks to the strong convergence of the temperature, we have
$$
\overline{\Pi\left(\frac{\vec{\mu}}{\vartheta}\right)} = {\frac{1}{\vartheta}\overline{\Pi(\vec{\mu})}}.
$$
Note also that
$$
\int_0^T\int_\Omega  |\nabla_x \vec{\eta}^{\,\varepsilon}_n|\dx \dt \le C(\varepsilon)
$$
and that the vector $\bm{R}_n:=(\varrho_{n,i}, \varrho_{n,i} \bm{v}_n + \bm{J}_{n,i})$ fulfils{,} thanks to \eqref{1.mass} and the a priori estimates \eqref{estimate_energy_2}--\eqref{entropy_estimates_2} combined with the growth conditions,
$$
\int_0^T\int_\Omega | \Div_{t,x} \bm{R}_n| \dx \dt \le C(\mbox{data}), \quad
\bm{R}_n \rightharpoonup \overline{\bm{R}} \quad\textrm{weakly in } L^{p}(\Omega_T)
$$
for some $p>1$. Hence, we are in the position to use the div-curl lemma (for each component $i$) and conclude that
\begin{equation}
\label{key2}
\overline{\vec{\eta}^{\,\varepsilon} \cdot \vec{\varrho}} = \overline{\vec{\eta}^{\,\varepsilon}}  \cdot \vec{\varrho}{.}
\end{equation}
We already know that 
$\rho_n \to \rho \textrm{ strongly in }L^1(\Omega_T)$.
Consequently, {by Egorov's theorem}, for any $\delta>0${,} we can find a measurable set $Q_{\delta}\subset \Omega_T\cap\{{\delta<\rho<1/\delta}\}$ such that $|(\Omega_T\cap\{{\delta<\rho<1/\delta}\})\setminus Q_{\delta}|\le \delta$ and
$$
\rho_n \to \rho \quad\textrm{strongly in } L^{\infty}(Q_{\delta}).
$$
Therefore
$$
\vec{\varrho}_n \rightharpoonup^* \vec{\varrho} 
\quad\textrm{weakly$^*$ in } L^{\infty}(Q_{\delta}).
$$

Now, we turn back to \eqref{key2} and consider that identity only on the set $Q_{\delta}$. Since on this set{,} we have an $L^{\infty}$ bound for $\vec{\varrho}_n$, we can let $\varepsilon \to 0_+$ on both sides and conclude that
\begin{equation*}
\overline{\Pi\left(\frac{\vec{\mu}}{\vartheta}\right) \cdot \vec{\varrho}} = \overline{\Pi\left(\frac{\vec{\mu}}{\vartheta}\right)}  \cdot \vec{\varrho} \quad\mbox{in }Q_\delta.
\end{equation*}
Due to the strong convergence of the temperature, we see that also
\begin{equation}
\label{key4}
\overline{\Pi(\vec{\mu})\cdot \vec{\varrho}} = \overline{\Pi(\vec{\mu})}  \cdot \vec{\varrho} \quad\mbox{in }Q_\delta.
\end{equation}
From \eqref{1.mu}, we infer \eqref{Pimu} below, and from \eqref{entropy_estimates_2}, \eqref{est_temp_2}, and \eqref{density_2}, we conclude \eqref{logmu.bound} below ($C_i\in\R$ is some constant), i.e.
\begin{align}\label{Pimu}
&(\Pi\vec\mu_n)_i = \frac{\gamma}{\gamma-1}\left(
\sum_{j=1}^N\frac{\varrho_{n,j}}{m_j}\right)^{\gamma-1}
\bigg(
\frac{1}{m_i} - \frac{1}{N}\sum_{j=1}^N\frac{1}{m_j}
\bigg) \\
&\phantom{(\Pi\vec\mu_n)_i =}+\frac{1}{m_i}\ln\varrho_{n,i} - \frac{1}{N}\sum_{j=1}^N\frac{1}{m_j}\ln\varrho_{n,j}
+C_i, \nonumber \\
\label{logmu.bound}
&\bigg\| \frac{1}{m_i}\ln\varrho_{n,i} - \frac{1}{N}\sum_{j=1}^N\frac{1}{m_j}\ln\varrho_{n,j}\bigg\|_{L^p(\Omega_T)}
\leq C\quad\mbox{for some }p>1.
\end{align} 

On the other hand, there exists a constant $c_0>0$ such that
\begin{align}\label{logmu.ineq}
\sum_{i=1}^N\left|\frac{1}{m_i}\ln\varrho_i - \frac{1}{N}\sum_{j=1}^N\frac{1}{m_j}\ln\varrho_j\right| + 
\alpha_0|\ln\rho| + 1 \geq c_0\sum_{i=1}^N\ln\frac{\rho}{\varrho_i}\quad \mbox{for all }\vec\varrho\in\R^N_+
\end{align}
with $\alpha_0 = \sum_{i=1}^N|m_i^{-1}-N^{-1}\sum_{j=1}^N m_j^{-1}|$ and $\rho = \sum_{i=1}^N \varrho_i$; {see Lemma \ref{lem.aux} below}. We infer from \eqref{logmu.bound}, \eqref{logmu.ineq}, and the uniform positivity and boundedness of $\rho_n$ on $Q_\delta$ (for $n$ large) that
\begin{align}\label{logrho.bound}
\left\|\ln \varrho_{n,i} \right\|_{L^p(Q_\delta)}\leq C(\delta),\qquad i=1,\ldots,N.
\end{align}
In particular, $(-\ln\varrho_{n,i})_+$ is bounded in $L^1(Q_\delta)$. The convexity of $s\in\R_+\mapsto (-\ln s)_+\in\R$ and the weak lower semicontinuity of convex functionals imply that the $L^\infty(Q_\delta)$ weak-* limit $\varrho_{i}$ of $\varrho_{n,i}$ is positive a.e.~in $Q_\delta$. Given that $\delta>0$ is arbitrary, this means that the partial mass densities $\varrho_{i}$ are a.e.\ positive outside the vacuum regions.
\end{proof}

{
Prove the key inequality \eqref{logmu.ineq}.

\begin{lemma}\label{lem.aux}
Let $\alpha_0 = \sum_{i=1}^N|m_i^{-1}-N^{-1}\sum_{j=1}^N m_j^{-1}|$. Then there exists a constant $c_0>0$ such that inequality \eqref{logmu.ineq} holds for all $\vec\rho\in\R_+^N$.
\end{lemma}

\begin{proof}
Set $w_i:=1/m_i$, $\bar w:=N^{-1}\sum_{j=1}^N w_j$, 
and $d_i:=\ln(\rho/\varrho_i)$ for $i=1,\ldots,N$. Since $\varrho_i\le\rho$, we have $d_i\ge 0$, 
and since $\rho\le N\max_j\varrho_j$, there exists $k\in\{1,\ldots,N\}$ such that $d_k\le\ln N$. 
We insert $\ln\varrho_j=\ln\rho-d_j$ into the definition of 
$A_i:=m_i^{-1}\ln\varrho_i - N^{-1}\sum_{j=1}^N m_j^{-1}\ln\varrho_j$ to find that
$$
A_i = (w_i-\bar w)\ln\rho - B_i, \quad\mbox{where } B_i := w_i d_i - \frac1N\sum_{j=1}^N w_j d_j,
$$
and hence $\sum_{i=1}^N|B_i|\le \alpha_0|\ln\rho| + \sum_{i=1}^N|A_i|$. 
It follows from $w_id_i - w_kd_k = B_i - B_k$ that
$w_i d_i \le \ln N/M_* + 2\sum_{j=1}^N|B_j|$ for all $i$. Multiplying by $m_i\le M^*$ and summing over $i$ yields
$$
\sum_{i=1}^N\ln\frac{\rho}{\varrho_i} \le 2NM^*\bigg(\sum_{i=1}^N|A_i| + \alpha_0|\ln\rho|\bigg) + \frac{NM^*\ln N}{M_*}
\le K\bigg(\sum_{i=1}^N|A_i| + \alpha_0|\ln\rho| + 1\bigg),
$$
where $K:=\max\{2NM^*,\, NM^*\ln N/M_*\}$. This proves the lemma with $c_0 = 1/K$.
\end{proof}

We proceed with the proof of Theorem \ref{thm.ex}. 
It follows from \eqref{entropy_estimates_2} that $\vec\zeta_n=\Pi(\vec\mu_n/\vartheta_n)$ is bounded in 
$L^2(0,T;W^{1,2}(\Omega))\cap L^q(\Omega_T)$, so that, up to a subsequence, $\vec\zeta_n\rightharpoonup\vec\zeta$ 
weakly in these spaces, and $\vec\zeta\in\mathrm{span}\{\vec1\}^\perp$ a.e. Since $M_{ij}(\vec\varrho_n,\vartheta_n)$, 
$M_i(\vec\varrho_n,\vartheta_n)/\vartheta_n$ converge a.e.\ and are bounded in $L^{2+\delta}(\Omega_T)$ 
(here $\beta_4<\gamma/3$, $\beta_5<4/3$ are used), we have $\bm J_{n,i}\rightharpoonup\bm J_i$ and 
$\bm Q_n/\vartheta_n\rightharpoonup\bm Q/\vartheta$, with $\bm J_i$, $\bm Q$ as in Definition~\ref{weak_solution}, 
in all of $\Omega_T$.

By Lemma~\ref{lem.conv_partial_densities}, $\vec\varrho_n\to\vec\varrho$ a.e., and $\varrho_i>0$ a.e.\ in $\Omega_T^+$. 
Since $(\vec\varrho,\vartheta)\mapsto\Pi(\vec\mu(\vec\varrho,\vartheta)/\vartheta)$ is continuous on $\R_+^N\times\R_+$, 
we obtain $\vec\zeta_n\to\Pi(\vec\mu(\vec\varrho,\vartheta)/\vartheta)$ a.e.\ in $\Omega_T^+$, and, since $\vec\zeta_n$ 
is bounded in $L^q$, $q>1$, this limit coincides with $\vec\zeta$ in $\Omega_T^+$. This proves the compatibility of the non-vacuum set.

The reaction rates $r_i(\vec\zeta_n,\vartheta_n,\rho_n)$ are bounded in $L^p(\Omega_T)$ for some $p>1$ by \eqref{1.r} and 
the conditions on $\beta_1,\beta_2,\beta_3$. They converge a.e.\ in $\Omega_T^+$, hence 
$\mathbf 1_{\Omega_T^+}r_i(\vec\zeta_n,\vartheta_n,\rho_n)\to\mathbf 1_{\Omega_T^+}r_i(\vec\zeta,\vartheta,\rho)$ strongly in 
$L^1(\Omega_T)$ by Vitali's theorem, and we define $\hat r_i$ as the weak limit of 
$\mathbf 1_{\Omega_T^0}r_i(\vec\zeta_n,\vartheta_n,\rho_n)$; clearly $\sum_i\hat r_i=0$. In the same way, 
$\mathbf 1_{\Omega_T^+}\zeta_{n,i}M_{ij}(\vec\varrho_n,\vartheta_n)$ and $\mathbf 1_{\Omega_T^+}\zeta_{n,i}M_i(\vec\varrho_n,\vartheta_n)/\vartheta_n$ 
converge strongly in $L^2(\Omega_T)$ (a.e.\ convergence and a bound in $L^{2+\delta}$, obtained by interpolating 
$L^2(0,T;L^6(\Omega))$ and $L^q(\Omega_T)$, $q>2$), so that 
$\mathbf 1_{\Omega_T^+}\sum_i\zeta_{n,i}\bm J_{n,i}\rightharpoonup\mathbf 1_{\Omega_T^+}\sum_i\zeta_i\bm J_i$ weakly in $L^1(\Omega_T)$. 
We define $\hat{\bm F}$ as the weak limit of $-\mathbf 1_{\Omega_T^0}\sum_i\zeta_{n,i}\bm J_{n,i}$.

Finally, the production terms on the left-hand side of the entropy inequality are handled by weak lower 
semicontinuity (the integrand is a nonnegative quadratic form in $(\na\vec\zeta_n,\na\ln\vartheta_n)$ with a.e.\ 
converging coefficients), Fatou's lemma for $-\mathbf 1_{\Omega_T^+}\sum_i r_i\zeta_{n,i}\ge 0$, and by dropping the 
nonnegative term $-\mathbf 1_{\Omega_T^0}\sum_i r_i\zeta_{n,i}$. Together with the convergences shown above and 
Vitali's theorem for the remaining terms, this shows that the limit is a weak solution in the sense of 
Definition~\ref{weak_solution}.}

\end{document}